\documentclass[10pt]{amsart}

\usepackage{amssymb,mathtools}
\usepackage{lmodern}
\usepackage{microtype}
\usepackage{enumitem}
\usepackage[section]{placeins}
\usepackage{tikz}
\usepackage[style=alphabetic]{biblatex}
\usepackage{hyperref}

\makeatletter

\@addtoreset{equation}{section}
\makeatother

\hypersetup{
 colorlinks,
 linkcolor={teal},
 citecolor={teal},
 urlcolor={teal},
}

\calclayout

\DeclareFieldFormat
  [article,book,inbook,incollection,inproceedings,patent,thesis,unpublished]
  {title}{\emph{#1\isdot}}

\theoremstyle{plain}
\newtheorem{theorem}{Theorem}[section]
\newtheorem{lemma}[theorem]{Lemma}
\newtheorem{corollary}[theorem]{Corollary}
\newtheorem{proposition}[theorem]{Proposition}

\theoremstyle{definition}
\newtheorem{definition}[theorem]{Definition}
\newtheorem{example}[theorem]{Example}
\newtheorem{remark}[theorem]{Remark}



\newcommand{\R}{\mathbb{R}}
\newcommand{\C}{\mathbb{C}}
\newcommand{\ZZ}{\mathbb{Z}}
\newcommand{\Lk}{\mathrm{Lk}}
\DeclareMathOperator{\rank}{rank}
\DeclareMathOperator{\codim}{codim}
\DeclareMathOperator{\sgn}{sgn}
\newcommand{\A}{\mathcal{A}}
\newcommand{\T}{\mathcal{T}}
\newcommand{\Hc}{\mathcal{H}}
\DeclareMathOperator{\id}{id}
\newcommand{\M}{\mathcal{M}}

\newcommand{\eps}{\varepsilon}

\newcommand{\cart}{\mathbin{\Box}}

\begin{document}

\title{Asphericity and discrete asphericity of real hyperplane arrangements}
\author{Ye Liu}
\address{Department of Applied Mathematics, Xi’an Jiaotong-Liverpool University, Suzhou, Jiangsu 215123, P. R. China}
\email{yeliumath@gmail.com}

\author{So Yamagata}
\address{Department of Applied Mathematics, Fukuoka University, Fukuoka, Japan}
\email{so.yamagata@fukuoka-u.ac.jp}

\date{\today}

\begin{abstract}
    We prove that if the complement of the complexification of a finite central real hyperplane arrangement is aspherical, then its tope graph is discretely aspherical, that is, its discrete homotopy groups vanish in all degrees $n\geq2$.
    Our proof gives a criterion for discrete asphericity of graphs in terms of non-positive curvature, which also applies to the tope graphs of finite simple clean oriented matroids.
    For arrangements of rank three, we determine the homotopy type of the associated Boolean cube complex and the discrete fundamental group of the tope graph in terms of the intersection lattice.
\end{abstract}

\maketitle
\setcounter{tocdepth}{1}

\section{Introduction}
One of the fundamental problems in the study of hyperplane arrangements is to determine the homotopy type of their complements.
In particular, it is important to determine when the complement of a complex hyperplane arrangement is aspherical.
A basic example is the braid arrangement, whose complement is the configuration space of ordered distinct points in $\C$.
Fadell and Neuwirth~\cite{Fadell1962} proved that this space is a classifying space for the pure braid group. More generally, Falk and Randell~\cite{Falk1985} introduced fiber-type arrangements, which also have aspherical complements (see also~\cite{Terao1986}).

Throughout this paper, let $\A$ be a finite central real hyperplane arrangement in $V=\R^\ell$.
We denote its complexification by $\A\otimes\C=\{H\otimes_{\R}\C\mid H\in\A\}$ and its complement by
\begin{equation*}
    M(\A\otimes\C)=(V\otimes_{\R}\C)\setminus\bigcup_{H\in\A}(H\otimes_{\R}\C).
\end{equation*}
Several results on the topology of $M(\A\otimes\C)$ can be obtained from the combinatorial structure of $\A$.
For example, Deligne~\cite{Deligne1972} proved that if $\A$ is simplicial, then $M(\A\otimes\C)$ is aspherical.
Salvetti~\cite{Salvetti1987} constructed a finite CW complex homotopy equivalent to $M(\A\otimes\C)$ based on the underlying oriented matroid.
Falk~\cite{Falk1995} provided a combinatorial test for the asphericity of $M(\A\otimes\C)$ in the case $V=\R^3$.

The real complement $V\setminus \cup_{H\in\A}H$ is a disjoint union of regions.
Each region is also called a \emph{chamber}, or a \emph{tope} of $\A$. Let $\T(\A)$ be the set of topes.
The \emph{tope graph} $G(\A)$ is the graph with vertex set $\T(\A)$ in which two vertices are adjacent if and only if the corresponding chambers are separated by exactly one
hyperplane in $\A$.
Despite its elementary construction, the tope graph $G(\A)$ determines the underlying oriented matroid of $\A$ up to reorientation and relabeling~\cite[Theorem~4.2.14]{Bjorner1999}.

The aim of this paper is to study the relation between the classical homotopy of $M(\A\otimes\C)$ and the discrete homotopy of $G(\A)$.
Discrete homotopy, also called $A$-homotopy, is defined directly in terms of graph maps and associates homotopy groups to a graph.
These groups can be nontrivial in degrees greater than one, even though the ordinary geometric realization of a graph is one-dimensional.
Our main result is the following theorem.

\begin{theorem}\label{main}
    Let $\A$ be a finite central real hyperplane arrangement.
    If $M(\A\otimes\C)$ is aspherical, then $G(\A)$ is discretely aspherical (see Definition~\ref{discrete-asphericity}).
\end{theorem}
In particular, the non-vanishing of a higher discrete homotopy group of the tope graph provides an obstruction to the asphericity of the complexified complement.
This allows one to approach the \(K(\pi,1)\) problem using discrete homotopy invariants of a graph naturally associated with the arrangement.

After recalling some basic notions of discrete homotopy theory in Section~\ref{pre}, we prove Theorem~\ref{main} in Section~\ref{mainproof} in three steps.
In the first step (Subsection~\ref{asph-clean}), we recall Yoshinaga's theorem (Theorem~\ref{thm:Yoshinaga}), which implies that $\A$ is clean whenever $M(\A\otimes\C)$ is aspherical.
In the second step (Subsection~\ref{clean-NPC}), we show by a combinatorial argument that if $\A$ is clean, then every vertex link of the Boolean cube complex $K(\A)$ is a flag complex.
By Gromov's link condition, it follows that $K(\A)$ is non-positively curved.
In the third step (Subsection~\ref{NPC-disasph}), we establish a sufficient condition for the discrete asphericity of a graph in terms of non-positive curvature and apply it to $G(\A)$.
The converses of these three implications are false, as shown in Remark~\ref{clean-not-asph}, Example~\ref{npc-not-clean}, and Example~\ref{disasph-not-NPC}, respectively.
The second and third steps also apply to clean oriented matroids without assuming realizability.
In particular, Corollary~\ref{clean-om} establishes discrete asphericity for their tope graphs.
In Subsection~\ref{rank-three}, we determine the homotopy type of the Boolean cube complex and the discrete fundamental group of the tope graph for arrangements of rank three.
In particular, both are determined by the intersection lattice.

\section{Discrete homotopy theory of graphs}\label{pre}
In this section, we recall basic notions and results of discrete homotopy theory of graphs, following~\cite{Barcelo2005,Babson2006,Carranza2024}.
We also recall the relationship between discrete homotopy groups and ordinary homotopy groups via the cubical nerve construction.
Throughout this paper, all graphs are simple and undirected.
For a graph $G$, we write $V_G$ for its vertex set and $\sim$ for its adjacency relation, which is symmetric and irreflexive.

\begin{definition}
    Let $G$ and $H$ be graphs.
    \begin{itemize}
        \item A \emph{graph map} $f:G\to H$ is a map $V_G\to V_H$ such that $u\sim v$ implies $f(u)=f(v)$ or $f(u)\sim f(v)$.
        \item The \emph{Cartesian product} $G\cart H$ is the graph with vertex set $V_G\times V_H$ in which $(u_1,v_1)\sim(u_2,v_2)$ if either $u_1=u_2$ and $v_1\sim v_2$, or $u_1\sim u_2$ and $v_1=v_2$.
    \end{itemize}
\end{definition}

A \emph{subgraph} $A\subseteq G$ is a graph with $V_A\subseteq V_G$ such that adjacency in $A$ implies adjacency in $G$.
For subgraphs $A\subseteq G$ and $B\subseteq H$, a \emph{relative graph map} $f:(G,A)\to(H,B)$ is a graph map $f:G\to H$ whose restriction to $A$ is a graph map $A\to B$.

\begin{definition}
    For an integer $m\geq0$, let $I_m$ be the path graph with vertex set $\{0,1,\dots,m\}$.
    We also use the infinite path graph $I_\infty$, whose vertex set is $\ZZ$.
    In both graphs, two vertices $i$ and $j$ are adjacent if and only if $|i-j|=1$.
\end{definition}

\begin{definition}
    Two graph maps $f,g:G\to H$ are said to be \emph{discretely homotopic}, denoted by $f\simeq g$, if there exist an integer $m\geq0$ and a graph map $\phi:G\cart I_m\to H$ such that $\phi(\bullet,0)=f$ and $\phi(\bullet,m)=g$.
    We call $\phi$ a \emph{discrete homotopy} from $f$ to $g$.

    If $f,g:(G,A)\to(H,B)$ are relative graph maps, such a homotopy is called a \emph{relative homotopy} if its restriction to $A\cart I_m$ is a graph map $A\cart I_m\to B$.
    When $B$ consists of a single vertex $b$, we call these relative maps and homotopies \emph{based graph maps} and \emph{based homotopies}, respectively, and write $(H,b)$ for $(H,\{b\})$.
\end{definition}

For $n\geq1$, we denote by $I_m^{\cart n}$ and $I_\infty^{\cart n}$ the $n$-fold Cartesian products of $I_m$ and $I_\infty$, respectively.
For an integer $M\geq0$, let $I_{\geq M}^{\cart n}$ be the induced subgraph of $I_\infty^{\cart n}$ on the vertices $(u_1,\dots,u_n)\in\ZZ^n$ such that $|u_i|\geq M$ for some $i$.

\begin{definition}
    Let $G$ be a graph, $b\in V_G$, and $n\geq1$.
    The \emph{$n$-th discrete homotopy group} of $G$ at $b$ is defined by
    \begin{equation*}
        A_n(G,b)=\left\{f:(I_\infty^{\cart n},I_{\geq M}^{\cart n})\longrightarrow(G,b)\ \middle|\ M\geq0\right\}/\simeq,
    \end{equation*}
    where $f\simeq g$ if there exist integers $M,m\geq0$ and a based homotopy
    \begin{equation*}
        \phi:(I_\infty^{\cart n}\cart I_m,I_{\geq M}^{\cart n}\cart I_m)\longrightarrow(G,b)
    \end{equation*}
    from $f$ to $g$.
\end{definition}

Based homotopy defines an equivalence relation on the graph maps considered above.
Concatenation along a coordinate induces a group structure on $A_n(G,b)$, which is abelian for $n\geq2$ (see~\cite{Babson2006,Carranza2024}).
The identity element is represented by the constant map at $b$.
For later use, we record how to represent discrete homotopy classes by maps from Cartesian powers of finite path graphs.

\begin{remark}\label{rem:finite-grid}
    For integers $n,m\geq1$, let $\partial I_m^{\cart n}$ denote the induced subgraph of $I_m^{\cart n}$ on the vertices $(u_1,\dots,u_n)\in\{0,\dots,m\}^n$ such that $u_i\in\{0,m\}$ for some $i$.
    Every element of $A_n(G,b)$ can be represented by a graph map $f:(I_m^{\cart n},\partial I_m^{\cart n})\longrightarrow(G,b)$ for some $m\geq1$.
    Indeed, a representative that is constant at $b$ on $I_{\geq M}^{\cart n}$, with $M\geq1$, is determined by its restriction to the induced subgraph on $\{-M,\dots,M\}^n$.
    Translation by $(M,\dots,M)$ identifies this subgraph with $I_{2M}^{\cart n}$ and its boundary with $\partial I_{2M}^{\cart n}$.
    Integer translations of a representative do not change its based homotopy class.
    To see this, translate one coordinate by one step at a time and choose a common finite box containing the supports throughout the homotopy.
    Conversely, a graph map $(I_m^{\cart n},\partial I_m^{\cart n})\to(G,b)$ extends to a based graph map on $I_\infty^{\cart n}$ by assigning the value $b$ to every vertex in $\ZZ^n\setminus\{0,\dots,m\}^n$.
    A based homotopy between such maps extends in the same way.
    In particular, if such a representative admits a based homotopy to the constant map at $b$, then it represents the trivial element of $A_n(G,b)$.
\end{remark}

Motivated by the classical notion of asphericity, we introduce the following terminology.

\begin{definition}\label{discrete-asphericity}
    A connected graph $G$ is called \emph{discretely aspherical} if $A_n(G,b)=0$ for every $n\geq2$ and every $b\in V_G$.
\end{definition}

Let us briefly recall the cubical construction associated to a graph.
\begin{definition}
    Let $G$ be a graph.
    The \emph{$1$-nerve} of $G$ is the cubical set with connections $N_1G$ whose $n$-cubes are the graph maps from $I_1^{\cart n}$ to $G$.
    Thus,
    \begin{equation*}
        (N_1G)_n=\operatorname{Hom}_{\mathsf{Graph}}(I_1^{\cart n},G),
    \end{equation*}
    where $I_1^{\cart 0}=I_0$.
    Its face, degeneracy, and connection maps are given by precomposition with the maps that insert a constant coordinate $0$ or $1$, delete a coordinate, and replace two adjacent coordinates by their minimum or maximum, respectively (see~\cite{Carranza2024} for details).
    We denote its \emph{geometric realization} by $|N_1G|$.
    It is obtained by taking a copy of $[0,1]^n$ for each graph map $I_1^{\cart n}\to G$ and making the identifications induced by the same coordinate operations on the topological cubes.
\end{definition}

The space $|N_1G|$ is a CW complex whose $0$-cells correspond to the vertices of $G$, and it is path-connected whenever $G$ is connected.
Its homotopy groups recover the discrete homotopy groups of $G$ by the following theorem.

\begin{theorem}[{\cite[Theorem~5.1]{Carranza2024}}]\label{thm:CarranzaKapulkin}
    For a graph $G$, a vertex $b\in V_G$, and $n\geq1$, there is a natural isomorphism
    \begin{equation*}
        A_n(G,b)\cong\pi_n(|N_1G|,b).
    \end{equation*}
\end{theorem}

Thus a connected graph $G$ is discretely aspherical if and only if $|N_1G|$ is aspherical.
In degree one, the discrete fundamental group can also be computed from the following two-dimensional CW complex.

\begin{proposition}[{\cite[Proposition~5.12]{Barcelo2001}}]
    \label{prop:discrete-fundamental-group}
    Let $G$ be a connected graph, and let $X_G$ be the CW complex obtained from $G$ by attaching a $2$-cell along each simple $3$-cycle and each simple $4$-cycle.
    Then, for every vertex $b\in V_G$, there is an isomorphism
    \begin{equation*}
        A_1(G,b)\cong\pi_1(X_G,b).
    \end{equation*}
\end{proposition}

\section{The proof}\label{mainproof}
\subsection{Asphericity implies cleanliness}\label{asph-clean}
Let $\A$ be a finite central real hyperplane arrangement in $V=\R^\ell$.
Its intersection lattice $L(\A)$ consists of the intersections of subarrangements, including the empty intersection $V$, ordered by reverse inclusion.
For $X\in L(\A)$, the localization of $\A$ at $X$ is $\A_X=\{H\in\A\mid X\subseteq H\}$.
The rank of $\A$ is given by $\codim(\bigcap_{H\in\A}H)$, and $\A$ is said to be \emph{essential} if $\rank(\A)=\ell$.
For each $H\in\A$, fix a defining linear form $\alpha_H\in V^*$ such that $H=\ker(\alpha_H)$.
We call $\A$ \emph{Boolean} if the defining forms
$\{\alpha_H\mid H\in\A\}$ are linearly independent.

A \emph{sign vector} on $\A$ is a map $\varepsilon\colon\A\to\{+,-\}$.
Writing $\varepsilon_H=\varepsilon(H)$ for $H\in\A$, we define the associated system of half-spaces by
\begin{equation*}
    \Hc(\varepsilon)=(H^{\varepsilon_H}\mid H\in\A), \text{ where }H^{\pm}\coloneqq\{ x\in V\mid\pm\alpha_H(x)>0\}.
\end{equation*}
For a subarrangement $\A'\subseteq\A$, we denote by $\varepsilon\vert_{\A'}$ the restriction of $\varepsilon$ to $\A'$.
\begin{definition}
    For $\varepsilon\in\{+,-\}^{\A}$, we say that $\Hc(\varepsilon)$ is \emph{globally consistent} if
    \begin{equation*}
        \bigcap_{H\in\A}H^{\varepsilon_H}\neq\emptyset.
    \end{equation*}
\end{definition}

We identify each chamber $T\in\T(\A)$ with its sign vector $(\sgn\alpha_H(T))_{H\in\A}\in\{+,-\}^{\A}$.
Under this identification, $\T(\A)\subseteq\{+,-\}^{\A}$ is the set of globally consistent sign vectors.

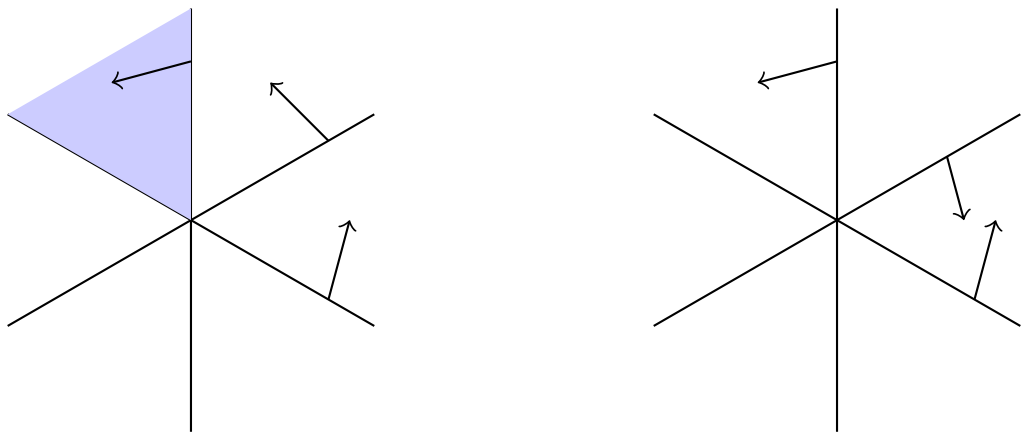
\begin{figure}[htbp]
    \centering
    \begin{tikzpicture}[scale=0.7]
        \coordinate (0) at (30:2);
        \coordinate (1) at (90:2);
        \coordinate (2) at (150:2);
        \coordinate (3) at (210:2);
        \coordinate (4) at (270:2);
        \coordinate (5) at (330:2);
        \draw (0) -- (3);
        \draw (1) -- (4);
        \draw (2) -- (5);
        \fill[blue!20] (0,0) -- (90:2) -- (150:2) -- cycle;
        \draw[->] (30:1.5) -- (60:1.5);
        \draw[->] (90:1.5) -- (120:1.5);
        \draw[->] (330:1.5) -- (0:1.5);
    \end{tikzpicture}
    \hspace{0.1\columnwidth}
    \begin{tikzpicture}[scale=0.7]
        \coordinate (0) at (30:2);
        \coordinate (1) at (90:2);
        \coordinate (2) at (150:2);
        \coordinate (3) at (210:2);
        \coordinate (4) at (270:2);
        \coordinate (5) at (330:2);
        \draw (0) -- (3);
        \draw (1) -- (4);
        \draw (2) -- (5);
        \draw[->] (30:1.2) -- (0:1.2);
        \draw[->] (90:1.5) -- (120:1.5);
        \draw[->] (330:1.5) -- (0:1.5);
    \end{tikzpicture}
    \caption{Globally consistent (left) and globally inconsistent (right) choices of half-planes for three lines through the origin.}\label{fig:consistency}
\end{figure}

\begin{definition}\label{defi:consistency}
    Let $X\in L(\A)$.
    We say that the system $\Hc(\varepsilon)$ is \emph{consistent at $X$} if
    \begin{equation*}
        \bigcap_{H\in{\A_X}}H^{\varepsilon_H}\neq\emptyset.
    \end{equation*}
\end{definition}
For each integer $p\geq1$, let $\Sigma_p(\A)$ denote the set of sign vectors $\varepsilon$ such that $\Hc(\varepsilon)$ is consistent at every $X\in L(\A)$ with $\codim(X)\leq p$.
In particular,
\begin{equation*}
    \Sigma_1(\A)=\{+,-\}^{\A},\qquad\Sigma_p(\A)=\T(\A)\quad\text{whenever }p\geq\rank(\A).
\end{equation*}
Figure~\ref{fig:consistency} illustrates globally consistent and globally inconsistent systems.
The arrows indicate the chosen half-spaces, and the shading indicates their common intersection in the left-hand figure.
These sets form a decreasing filtration
\begin{equation*}
    \Sigma_1(\A)\supseteq\Sigma_2(\A)\supseteq\cdots,
\end{equation*}
which stabilizes at $\T(\A)$.
Yoshinaga~\cite{Yoshinaga2026} obtains the following obstruction to the asphericity of $M(\A\otimes\C)$ by constructing embedded spheres in it.

\begin{theorem}[{\cite[Theorem~5.1]{Yoshinaga2026}}]\label{thm:Yoshinaga}
    Let $\A$ be a finite central essential real hyperplane arrangement in $V=\R^\ell$, where $\ell\geq2$.
    \begin{itemize}
        \item If $\Sigma_p(\A)\supsetneq\Sigma_{p+1}(\A)$ for some $2\leq p\leq\ell-1$, then $\pi_p(M(\A\otimes\C))\neq0$.
        \item If $M(\A\otimes\C)$ is a $K(\pi,1)$, then $\Sigma_2(\A)=\cdots=\Sigma_\ell(\A)$.
    \end{itemize}
\end{theorem}
Following~\cite{Denham2026}, we call $\A$ \emph{clean} if $\Sigma_2(\A)=\T(\A)$.
For an essential arrangement of rank $\ell\geq2$, this is equivalent to $\Sigma_2(\A)=\Sigma_\ell(\A)$.
Since essentialization preserves the homotopy type of $M(\A\otimes\C)$ and the sets $\Sigma_p(\A)$, and arrangements of rank at most one are clean, Theorem~\ref{thm:Yoshinaga} implies that $\A$ is clean whenever $M(\A\otimes\C)$ is aspherical.

\begin{remark}\label{rem:three-coordinates}
    Let $\varepsilon$ be a sign vector on $\A$.
    Then $\varepsilon\in\Sigma_2(\A)$ if and only if the restriction of $\varepsilon$ to every subarrangement of at most three hyperplanes extends to a tope of $\A$.
    Indeed, let $X\in L(\A)$ with $\codim(X)=2$.
    Since every hyperplane in $\A_X$ contains $X$, the chosen half-spaces descend to open half-planes in the two-dimensional quotient space $V/X$.
    By assumption, any subfamily of at most three of these half-planes has nonempty intersection.
    Hence, by Helly's theorem (see~\cite[Theorem 1.3.2]{Matousek2002} for instance), their total intersection is nonempty.
    Thus $\Hc(\varepsilon)$ is consistent at $X$.
    Since consistency at flats of codimension at most one is automatic, we obtain $\varepsilon\in\Sigma_2(\A)$.
    Conversely, suppose that  $\varepsilon\in\Sigma_2(\A)$ and let $\A'\subseteq\A$ with $|\A'|\leq3$.
    If the defining forms of $\A'$ are linearly independent, every sign vector on $\A'$ extends to a tope of $\A$.
    Otherwise, $\A'$ is contained in a localization $\A_X$ with $\codim(X)\leq2$.
    Consistency at $X$ implies that the restriction $\varepsilon|_{\A'}$ extends to a tope of $\A$.
\end{remark}

\begin{remark}\label{clean-not-asph}
    Yoshinaga~\cite[Example~5.5]{Yoshinaga2026} gives an example of a clean arrangement whose complexification does not have aspherical complement.
    Denham, Dorpalen-Barry, and Proudfoot~\cite[Theorem~2.5]{Denham2026} show that cleanliness is equivalent to the quadraticity of the filtered Varchenko--Gelfand algebra with respect to its Heaviside generators.
    Quadraticity of its associated graded algebra, the Cordovil algebra, implies cleanliness~\cite[Corollary~2.6]{Denham2026}.
\end{remark}

\subsection{Cleanliness implies non-positive curvature}\label{clean-NPC}
A cube complex is a space obtained by gluing Euclidean unit
cubes along their faces by isometries.
We refer to~\cite{Bridson1999} for the basic theory of cube complexes.
We equip each cube complex with its intrinsic piecewise Euclidean metric.
For a vertex $v$ of a cube complex $K$, the link $\Lk_K(v)$ has a vertex for each edge direction at $v$ and a $k$-simplex for each $(k+1)$-dimensional cube incident to $v$.
A simplicial complex is called a \emph{flag complex} if every set of pairwise adjacent vertices spans a simplex.
A cube complex is called \emph{non-positively curved} if it is locally CAT(0) with respect to its piecewise Euclidean metric.
Gromov's celebrated link condition~\cite[Theorem II.5.20]{Bridson1999} states that a finite-dimensional cube complex is non-positively curved if and only if the link of each of its vertices is a flag complex.

Let $E$ be a finite set. Denote by $Q_E=\{+,-\}^E$ the hypercube graph, also regarded as the $1$-skeleton of the cube complex $[0,1]^E$ with the correspondence $0\leftrightarrow -$ and $1\leftrightarrow +$.
Given a vertex $u\in V_{Q_E}$ and a subset $S\subseteq E$, we denote by $u|_S\in V_{Q_S}$ the restriction of $u$ to $S$ and by $u^S\in V_{Q_E}$ the sign vector obtained from $u$ by reversing the signs in the coordinates in $S$.
In particular, $-u=u^E$.

For a nonempty vertex subset $\T\subseteq V_{Q_E}$, we define $K(\T)$ as the cube subcomplex of $[0,1]^E$ consisting of cubes all of whose vertices belong to $\T$.
We also write $\T|_S=\{u|_S \mid u\in\T\}\subseteq V_{Q_S}$ for $S\subseteq E$, and $-\T=\{-u\mid u\in \T\}$.

\begin{lemma}\label{cleanlemma}
    Suppose $\T$ satisfies the following conditions:
    \begin{enumerate}
        \item $\T=-\T$, and
        \item any $u\in V_{Q_E}$ with $u|_S\in \T|_S$ for all $S\subseteq E$ with $|S|\leq 3$ belongs to $\T$.
    \end{enumerate}
    Then every vertex link of $K(\T)$ is a flag complex.
\end{lemma}
\begin{proof}
    Fix $v\in\T$, and let $I\subseteq E$ index a clique in its link $\Lk_{K(\T)}(v)$, that is
    \begin{equation*}
        v^{\{i\}}\in \T \quad \forall i\in I \quad \text{and} \quad v^{\{i,j\}}\in\T \quad \forall i,j\in I, i\neq j.
    \end{equation*}
    We claim that $I$ indexes a simplex, that is, $v^J\in\T$ for every $J\subseteq I$.

    Choose $J\subseteq I$ and put $u=v^J$.
    Take $S\subseteq E$ with $|S|\leq 3$. If $|J\cap S|\leq 2$, then $u|_S=v^{J\cap S}|_S\in \T|_S$.
    If $|J\cap S|=3$, then $S\subseteq J$ and by condition (1), $u|_S=(-v)|_S\in (-\T)|_S=\T|_S$.
    In either case, we have $u|_S\in\T|_S$ whenever $|S|\leq 3$.
    By condition (2), $u\in\T$.
\end{proof}

Let $\A$ be a central real hyperplane arrangement with defining forms $\alpha_H$ for $H\in\mathcal A$.
Then the tope graph $G(\A)$ isometrically embeds in $Q_{\A}$. Let $\T(\A)$ be the set of topes.
We call $K(\A):=K(\T(\A))$ the \emph{Boolean cube complex} of $\A$.
\begin{proposition}\label{clean}
    If $\A$ is clean, then $K(\A)$ is non-positively curved.
\end{proposition}
\begin{proof}
    Since $\A$ is central, $\T(\A)=-\T(\A)$.
    By Remark~\ref{rem:three-coordinates} and the equality $\Sigma_2(\A)=\T(\A)$, the set $\T(\A)$ also satisfies condition (2) of Lemma~\ref{cleanlemma}.
    Hence every vertex link of $K(\A)$ is a flag complex by Lemma~\ref{cleanlemma}.
    The assertion follows from Gromov's link condition.
\end{proof}

The argument based on Lemma~\ref{cleanlemma} extends to oriented matroids without assuming realizability.
Let $\M$ be a finite simple oriented matroid on a ground set $E$, and let $\T(\M)$ denote its set of topes.
We refer to~\cite{Bjorner1999} for the basic theory of oriented matroids.
As in the realizable case, the tope graph $G(\M)$ isometrically embeds in $Q_E$, and we define the \emph{Boolean cube complex} of $\M$ by $K(\M):=K(\T(\M))$.

We call $\M$ \emph{clean} if any $u\in V_{Q_E}$ satisfying $u|_S\in\T(\M)|_S$ for every $S\subseteq E$ with $|S|\leq3$ belongs to $\T(\M)$.
By Remark~\ref{rem:three-coordinates}, this definition agrees with that of cleanliness for central real hyperplane arrangements.

Since $\T(\M)=-\T(\M)$, Lemma~\ref{cleanlemma} implies that $K(\M)$ is non-positively curved whenever $\M$ is clean.
We will use this observation in the next subsection.

The converse of Proposition~\ref{clean} is false, as the following example shows.
\begin{example}\label{npc-not-clean}
    Let $\A$ be the arrangement in $\R^3$ consisting of the seven planes
    \begin{equation*}
        x=0,\quad y=0,\quad z=0,\quad x-y=0,\quad y-z=0,\quad x-z=0,\quad x+y+z=0.
    \end{equation*}
    Put $H_0=\{x+y+z=0\}$ and $P=\{x+y+z=1\}$.
    Figure~\ref{deconing-and-cube-complex} shows the deconing of $\A$ at $P$ and the Boolean cube complex $K(\A)$.

    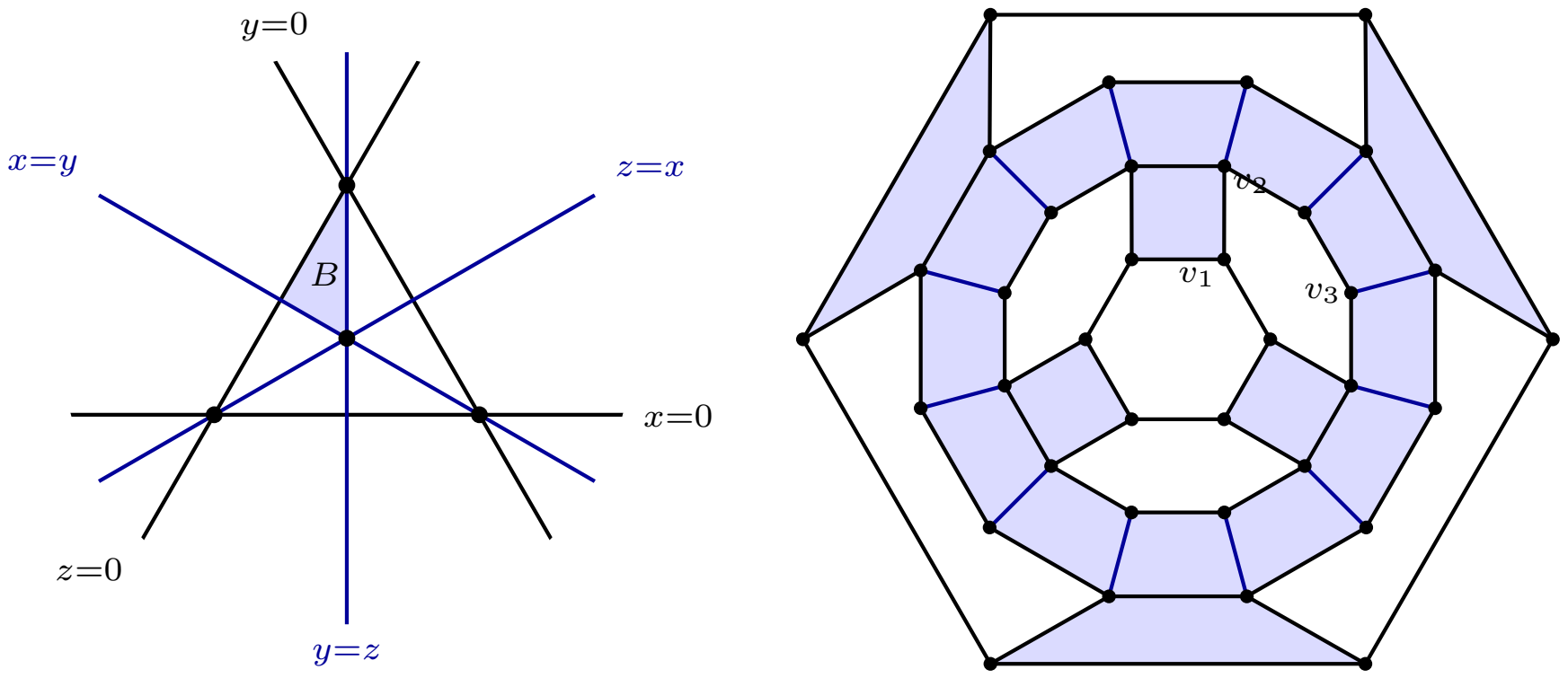
\begin{figure}[htbp]
        \centering
        \begin{tabular}{@{}c@{\hspace{1.4em}}c@{}}
            % (a) Deconing at x+y+z=1
            \begin{tikzpicture}[scale=0.98,baseline=(current bounding box.center)]
                \coordinate (G)   at (0,0);
                \coordinate (A)   at (90:1.15);
                \coordinate (Bpt) at (210:1.15);
                \coordinate (Cpt) at (330:1.15);
                \coordinate (Mab) at (150:0.575);

                \begin{scope}
                    \clip (0,0) circle (2.15);
                    % Shaded bounded chamber B = {x > y > z > 0}
                    \fill[blue!15] (G)--(A)--(Mab)--cycle;

                    % Three sides of the triangle: x=0, y=0, z=0
                    \foreach \ang in {0,120,240}{
                            \draw[thick,rotate=\ang] (-2.5,-0.575)--(2.5,-0.575);
                        }
                    % Three medians: y=z, z=x, x=y
                    \foreach \ang in {90,210,330}{
                            \draw[thick,blue!60!black] (\ang:-2.5)--(\ang:2.5);
                        }

                    % Four triple points
                    \foreach \P in {G,A,Bpt,Cpt}{
                            \fill (\P) circle (1.8pt);
                        }
                \end{scope}

                \node[font=\scriptsize] at (109:0.51) {\(B\)};

                % Line labels around the clip circle
                \node[right]                     at (344.5:2.18) {\(\scriptstyle x=0\)};
                \node[above]                     at (104.5:2.18) {\(\scriptstyle y=0\)};
                \node[below left]                at (224.5:2.18) {\(\scriptstyle z=0\)};
                \node[below,blue!60!black]       at (270:2.18)    {\(\scriptstyle y=z\)};
                \node[above right,blue!60!black] at (30:2.18)     {\(\scriptstyle z=x\)};
                \node[above left,blue!60!black]  at (150:2.18)    {\(\scriptstyle x=y\)};
            \end{tikzpicture}
             &
            % (b) Boolean cube complex K(A)
            \begin{tikzpicture}[scale=0.80,baseline=(current bounding box.center)]
                \def\ra{0.85}
                \def\rb{1.65}
                \def\rc{2.45}
                \def\rd{3.45}

                \foreach \k in {0,...,5}{
                        \coordinate (a\k) at (60*\k:\ra);
                        \coordinate (d\k) at (60*\k:\rd);
                    }
                \foreach \k in {0,...,11}{
                        \coordinate (b\k) at (30*\k+15:\rb);
                        \coordinate (c\k) at (30*\k+15:\rc);
                    }

                % 18 shaded square faces of K(A)
                \fill[blue!14] (a1)--(a2)--(b3)--(b2)--cycle;
                \fill[blue!14] (a3)--(a4)--(b7)--(b6)--cycle;
                \fill[blue!14] (a5)--(a0)--(b11)--(b10)--cycle;

                \foreach \k in {0,...,11}{
                        \pgfmathparse{int(mod(\k+1,12))}\let\kn\pgfmathresult
                        \fill[blue!14] (b\k)--(b\kn)--(c\kn)--(c\k)--cycle;
                    }

                \fill[blue!14] (c0)--(c1)--(d1)--(d0)--cycle;
                \fill[blue!14] (c4)--(c5)--(d3)--(d2)--cycle;
                \fill[blue!14] (c8)--(c9)--(d5)--(d4)--cycle;

                % Edges of the four cycles
                \draw[thick] (a0)--(a1)--(a2)--(a3)--(a4)--(a5)--cycle;
                \draw[thick] (b0)--(b1)--(b2)--(b3)--(b4)--(b5)--(b6)--(b7)--(b8)--(b9)--(b10)--(b11)--cycle;
                \draw[thick] (c0)--(c1)--(c2)--(c3)--(c4)--(c5)--(c6)--(c7)--(c8)--(c9)--(c10)--(c11)--cycle;
                \draw[thick] (d0)--(d1)--(d2)--(d3)--(d4)--(d5)--cycle;

                % Edges between the inner two and outer two cycles
                \draw[thick] (a1)--(b2) (a2)--(b3)
                (a3)--(b6) (a4)--(b7)
                (a5)--(b10) (a0)--(b11);
                \draw[thick] (c0)--(d0) (c1)--(d1)
                (c4)--(d2) (c5)--(d3)
                (c8)--(d4) (c9)--(d5);

                % 12 edges corresponding to crossing H_0
                \foreach \k in {0,...,11}{
                        \draw[thick,blue!60!black] (b\k)--(c\k);
                    }

                % Vertices
                \foreach \k in {0,...,5}{
                        \fill (a\k) circle (1.8pt) (d\k) circle (1.8pt);
                    }
                \foreach \k in {0,...,11}{
                        \fill (b\k) circle (1.8pt) (c\k) circle (1.8pt);
                    }

                % Representatives of the three vertex types
                \node[below left,inner sep=1.5pt]  at (a1) {\(\scriptstyle v_1\)};
                \node[below right,inner sep=1.5pt] at (b2) {\(\scriptstyle v_2\)};
                \node[left,inner sep=1.8pt]        at (b0) {\(\scriptstyle v_3\)};
            \end{tikzpicture}
        \end{tabular}
        \caption{Left: Deconing at $x+y+z=1$.
            Right: Boolean cube complex $K(\A)$, with its squares shaded.}
        \label{deconing-and-cube-complex}
    \end{figure}

    The deletion $\A\setminus\{H_0\}$ is linearly isomorphic to the essential braid arrangement of type $A_3$.
    Its $24$ chambers correspond to the possible orderings of $0,x,y,z$.
    The $12$ chambers in which $x,y,z$ have mixed signs are each divided into two by $H_0$, whereas the remaining chambers are not divided.
    Thus $\A$ has $36$ topes.

    The four cycles in the right-hand figure correspond, from the innermost to the outermost, to the topes with all positive coordinates, those with mixed signs and $x+y+z>0$, those with mixed signs and $x+y+z<0$, and those with all negative coordinates.
    Adjacency within each half-space determined by $H_0$ is given by adjacent transpositions in the orderings of $0,x,y,z$.
    The blue edges correspond to crossing $H_0$.
    The resulting graph has $36$ vertices, $60$ edges, and $18$ simple $4$-cycles, the latter giving the shaded squares of $K(\A)$.

    \emph{Non-cleanliness.}
    Let $T\in\T(\A)$ be the tope containing the shaded bounded chamber $B=\{(x,y,z)\in P\mid x>y>z>0\}$, and put $u=T^{\{H_0\}}$.
    Since $x,y,z>0$ implies $x+y+z>0$, we have $u\notin\T(\A)$.

    Let $S\subseteq\A$ with $|S|=3$.
    If $H_0\notin S$, then $u|_S=T|_S$.
    If $H_0\in S$, then the defining forms of the hyperplanes in $S$ are linearly independent, since the normal vector $(1,1,1)$ of $H_0$ does not lie in the span of any two normal vectors of the remaining hyperplanes.
    Hence every sign pattern on $S$ extends to a tope of $\A$.
    In either case, $u|_S$ extends to a tope of $\A$.
    By Remark~\ref{rem:three-coordinates}, we obtain
    \begin{equation*}
        u\in\Sigma_2(\A)\setminus\T(\A).
    \end{equation*}
    Thus $\A$ is not clean.

    \emph{Non-positive curvature.}
    Up to permutations of $x,y,z$ and simultaneous sign reversal, the vertices of $K(\A)$ fall into three types, represented by the topes
    \begin{align*}
        v_1 & : x>y>z>0,               \\
        v_2 & : x>y>0>z,\quad x+y+z>0, \\
        v_3 & : x>0>z>y,\quad x+y+z>0.
    \end{align*}
    Label the vertices of each link by the defining forms of the corresponding walls and put $h=x+y+z$.
    Two vertices of a link are adjacent if and only if reversing both corresponding signs yields a tope.
    Using the description of the topes above, we find that $\Lk_{K(\A)}(v_1)$ consists of the edge $\{x-y,z\}$ and the isolated vertex $y-z$, while $\Lk_{K(\A)}(v_2)$ and $\Lk_{K(\A)}(v_3)$ are the paths
    \begin{equation*}
        z\,\text{---}\,(x-y)\,\text{---}\,h\,\text{---}\,y
        \qquad\text{and}\qquad
        (y-z)\,\text{---}\,h\,\text{---}\,z,
    \end{equation*}
    respectively.
    Since the $1$-skeleta of these links contain no triangles, there are no higher-dimensional simplices in the links.
    In particular, all vertex links are flag complexes.
    By Gromov's link condition, $K(\A)$ is non-positively curved.
\end{example}

\subsection{Non-positive curvature implies discrete asphericity}\label{NPC-disasph}
Lutz~\cite[Theorem~1.1]{Lutz2021} showed that the higher discrete homotopy groups of a graph vanish if the graph contains neither triangles nor squares.
The following proposition extends the finite connected case of this result to the $1$-skeleta of certain non-positively curved cube complexes.
\begin{proposition}\label{NPC}
    Let $K$ be a finite connected cube complex with $1$-skeleton $G=K^{(1)}$.
    Suppose that the following conditions hold:
    \begin{enumerate}
        \item $K$ is non-positively curved.
        \item $G$ is a simple and triangle-free graph.
        \item Every simple $4$-cycle of $G$ bounds a square of $K$.
    \end{enumerate}
    Then, for every base vertex $b$ of $G$,
    \begin{equation*}
        A_1(G,b)\cong\pi_1(K,b),
        \qquad A_n(G,b)=0\quad\text{for all }n\geq2.
    \end{equation*}
    Moreover, $K\simeq|N_1G|$.
\end{proposition}

We first recall some terminology concerning median graphs.
Let $M$ be a connected graph equipped with the shortest path metric $d_M$.
For two vertices $x,y\in V_M$, we define the interval between $x$ and $y$ by
\begin{equation*}
    [x,y]_M=\{z\in V_M\mid d_M(x,z)+d_M(z,y)=d_M(x,y)\}.
\end{equation*}
An induced subgraph $C$ of $M$ is called \emph{convex} if $[x,y]_M\subseteq V_C$ for every pair $x,y\in V_C$.
We say that $M$ is a \emph{median graph} if, for any $x,y,z\in V_M$, the intersection
\begin{equation*}
    [x,y]_M\cap[y,z]_M\cap[x,z]_M
\end{equation*}
is a singleton, whose unique element is called the median of $x,y,z$.

\begin{lemma}\label{median}
    Let $M$ be a possibly infinite median graph, and let $b\in V_M$.
    For any finite graph $L$ and any graph map $g:L\to M$, there is a discrete homotopy from $g$ to the constant map at $b$ that fixes every vertex in $g^{-1}(b)$ throughout.
\end{lemma}
\begin{proof}
    We use the following standard isometric embedding of a median graph into a hypercube (see~\cite[p.~142]{Chepoi2000}).
    For a set $\Lambda$, let $\mathcal{P}_{\mathrm{fin}}(\Lambda)$ denote the family of finite subsets of $\Lambda$.
    There exist a set $\Lambda$ and an isometric embedding $\phi:V_M\to\mathcal{P}_{\mathrm{fin}}(\Lambda)$ such that
    \begin{equation*}
        \phi(b)=\varnothing\quad\text{and}\quad d_M(x,y)=|\phi(x)\triangle\phi(y)|\quad\text{for all }x,y\in V_M,
    \end{equation*}
    where $\triangle$ denotes symmetric difference.
    Since $L$ is finite and each $\phi(g(w))$ is finite, the union
    \begin{equation*}
        F=\bigcup_{w\in V_L}\phi(g(w))
    \end{equation*}
    is a finite subset of $\Lambda$.
    Define $C=\{x\in V_M\mid \phi(x)\subseteq F\}$.
    Then $b\in C$ and $g(V_L)\subseteq C$.
    Because $\phi$ is injective, $|C|\leq|\mathcal{P}(F)|=2^{|F|}$, so $C\subseteq V_M$ is finite.

    We claim that the induced subgraph of $M$ on $C$ is convex in $M$ and hence a finite median graph.
    Indeed, for any three finite sets $A,B,D$, we have
    \begin{equation*}
        |A\triangle B|+|B\triangle D|-|A\triangle D|=2\,|B\setminus(A\cup D)|+2\,|(A\cap D)\setminus B|.
    \end{equation*}
    If $u,v\in C$ and $y\in V_M$ belongs to $[u,v]_M$, then $|\phi(u)\triangle\phi(y)|+|\phi(y)\triangle\phi(v)|=|\phi(u)\triangle\phi(v)|$, which forces $\phi(y)\subseteq\phi(u)\cup\phi(v)\subseteq F$, so $y\in C$.
    Since $C$ is nonempty and convex, it is connected and $d_C(u,v)=d_M(u,v)$ for all $u,v\in C$.
    In particular, $[u,v]_C=[u,v]_M$.
    For any $u,v,w\in C$, we therefore have $[u,v]_C\cap[v,w]_C\cap[u,w]_C=[u,v]_M\cap[v,w]_M\cap[u,w]_M$.
    Since $M$ is median, this intersection is a singleton.
    Thus $C$ is a finite median graph.

    By Bandelt's retraction theorem~\cite{Bandelt1984}, the finite median graph $C$ is a retract of a finite hypercube $Q_k=\{0,1\}^k$.
    In particular, there exist graph maps $i:C\to Q_k$, $r:Q_k\to C$ such that $r\circ i=\id_C$.
    Put $z=i(b)=(z_1,\ldots,z_k)\in V_{Q_k}$.
    For $t=0,\ldots,k$, define $q_t:Q_k\to Q_k$ by
    \begin{equation*}
        q_t(x_1,\ldots,x_k)=(z_1,\ldots,z_t,x_{t+1},\ldots,x_k).
    \end{equation*}
    Each $q_t$ is a graph map.
    Moreover, consecutive values $q_t(x)$ and $q_{t+1}(x)$ differ in at most one coordinate, and $q_0=\id_{Q_k}$, $q_k(x)=z$ for all $x\in V_{Q_k}$, and $q_t(z)=z$ for all $t$.
    Therefore
    \begin{equation*}
        H:L\cart I_k\longrightarrow M,\qquad H(w,t)=r\bigl(q_t(i(g(w)))\bigr),
    \end{equation*}
    is a discrete homotopy from $g$ to the constant map at $b$ that fixes every vertex of $g^{-1}(b)$ at every step.
\end{proof}
\begin{proof}[Proof of Proposition~\ref{NPC}]
    By conditions (2) and (3), every attaching loop of a $2$-cell of $X_G$ is null-homotopic in $K$.
    Conversely, the attaching loop of each square of $K$ is either a simple $4$-cycle or a null-homotopic loop in $G$.
    Thus the attaching loops of the $2$-cells of $X_G$ and $K$ generate the same normal subgroup of $\pi_1(G,b)$.
    Since cells of dimension at least three do not affect the fundamental group,
    Proposition~\ref{prop:discrete-fundamental-group} gives $A_1(G,b)\cong\pi_1(K,b)$.

    Now let $n\geq 2$ and consider a graph map $f:(I_m^{\cart n},\partial I_m^{\cart n})\to (G,b)$ with $m\geq 2$.
    Let $D$ be the unit cubical subdivision of the topological cube $[0,m]^n$.
    We extend $f$ to a continuous map $f^{(1)}:D^{(1)}\to K^{(1)}$ by mapping each edge linearly onto an edge or collapsing it to a vertex.
    We claim that $f^{(1)}$ can be extended to a continuous map $f^{(2)}:D^{(2)}\to K$. Indeed, since $G$ is triangle-free, $f^{(1)}$ maps the boundary of each square of $D$ onto a vertex, an edge, a path with two edges, or a simple $4$-cycle in $G$.
    In the first three cases, the image is contractible.
    In the last case, the $4$-cycle bounds a square of $K$ by condition (3).
    Thus $f^{(1)}$ extends continuously over each square of $D$.

    The complex $D^{(2)}$ is simply connected since it has the same fundamental group as the contractible complex $D$.
    Hence, after choosing a boundary vertex $w$ and a lift $\widetilde{b}$ of $b$, the map $f^{(2)}$ admits a lift $\widetilde{f}^{(2)}:D^{(2)}\to\widetilde{K}$ with $\widetilde{f}^{(2)}(w)=\widetilde{b}$.
    Restricting the lift to vertices gives a graph map
    \begin{equation*}
        \widetilde{f}:I_m^{\cart n}\to \widetilde{K}^{(1)}.
    \end{equation*}
    Since $\partial I_m^{\cart n}$ is connected for $n\geq2$ and its edges map constantly to $b$, the uniqueness of path lifting implies that every boundary vertex maps to $\widetilde{b}$.

    By condition (1), $K$ is non-positively curved.
    By the Cartan--Hadamard theorem (see~\cite[Chapters~II.4--5]{Bridson1999}), $\widetilde{K}$ is CAT(0).
    Therefore the $1$-skeleton $\widetilde{K}^{(1)}$ is a median graph~\cite[Theorem 6.1]{Chepoi2000}.
    By Lemma~\ref{median}, $\widetilde{f}$ admits a discrete null-homotopy relative to $\partial I_m^{\cart n}$.
    Composing this homotopy with the covering projection $\widetilde{K}^{(1)}\to G$ gives a based discrete null-homotopy of $f$.
    Hence $A_n(G,b)=0$ for every $n\geq2$.
    Finally, $K$ is aspherical since $\widetilde{K}$ is CAT(0).
    By Theorem~\ref{thm:CarranzaKapulkin} and the preceding assertions, $|N_1G|$ is also aspherical and has fundamental group isomorphic to $\pi_1(K,b)$.
    Thus both spaces are Eilenberg--Mac Lane spaces of type $K(\pi_1(K,b),1)$, and hence $K\simeq |N_1G|$.
\end{proof}

Combining Proposition~\ref{NPC} with the observation on clean oriented matroids in Subsection~\ref{clean-NPC}, we obtain the following consequence.

\begin{corollary}\label{clean-om}
    Let $\M$ be a finite simple oriented matroid.
    If $\M$ is clean, then $K(\M)$ is non-positively curved and its tope graph $G(\M)$ is discretely aspherical.
    Moreover,
    \begin{equation*}
        K(\M)\simeq |N_1G(\M)|.
    \end{equation*}
\end{corollary}

\begin{proof}
    Since $\T(\M)=-\T(\M)$ and $\M$ is clean, Lemma~\ref{cleanlemma} and Gromov's link condition imply that $K(\M)$ is non-positively curved.
    The tope graph $G(\M)$ is a connected induced subgraph of $Q_E$ and coincides with the $1$-skeleton of $K(\M)$.
    In particular, it is triangle-free, and every simple $4$-cycle bounds a square of $K(\M)$.
    The remaining assertions follow from Proposition~\ref{NPC}.
\end{proof}

\begin{proof}[Proof of Theorem~\ref{main}]
    Let $\A$ be a real central hyperplane arrangement with $M(\A\otimes\C)$ aspherical.
    By Theorem~\ref{thm:Yoshinaga} and the subsequent discussion, the arrangement $\A$ is clean.
    By Proposition~\ref{clean}, $K(\A)$ is non-positively curved.
    Note that $G(\A)=K(\A)^{(1)}$ and all conditions of Proposition~\ref{NPC} are satisfied.
    Hence Proposition~\ref{NPC} implies that $G(\A)$ is discretely aspherical.
\end{proof}
We next give another criterion for discrete asphericity that does not require non-positive curvature.
It will be used in the next subsection to show that the converse of the implication in Proposition~\ref{NPC} is false.

\begin{lemma}\label{lem:contractible-pieces}
    Let $G$ be a finite connected triangle-free graph, and let $B_1,\dots,B_k$ be the induced subgraphs corresponding to a partition of $V_G$ into nonempty subsets.
    Suppose that the following conditions hold:
    \begin{enumerate}
        \item Every simple $4$-cycle of $G$ is contained in one of the $B_i$.
        \item For every $i$ and every $b\in V_{B_i}$, the identity map of $B_i$ is discretely homotopic to the constant map at $b$ relative to $\{b\}$.
    \end{enumerate}
    Let $e$ be the number of edges of $G$ joining vertices in distinct parts.
    Then, for every $b\in V_G$,
    \begin{equation*}
        A_1(G,b)\cong F_{e-k+1},\qquad A_n(G,b)=0\quad\text{for all }n\geq2,
    \end{equation*}
    where $F_r$ denotes the free group of rank $r$.
\end{lemma}
\begin{proof}
    By condition (2), each $B_i$ is connected and $A_1(B_i,b)=0$ for every $b\in V_{B_i}$.
    Hence $X_{B_i}$ is simply connected by Proposition~\ref{prop:discrete-fundamental-group}.
    Since $G$ is triangle-free, condition (1) implies that $X_G$ is obtained from the disjoint union of the $X_{B_i}$ by attaching the $e$ edges joining distinct parts.
    Let $\Gamma$ be the CW complex obtained from $X_G$ by collapsing each $X_{B_i}$ to a vertex.
    By the van Kampen theorem, the quotient map $q:X_G\to\Gamma$ induces an isomorphism on fundamental groups.
    Since $\Gamma$ is connected and consists of $k$ vertices and $e$ edges, we have
    \begin{equation*}
        A_1(G,b)\cong\pi_1(X_G,b)\cong\pi_1(\Gamma)\cong F_{e-k+1}.
    \end{equation*}

    Let $\widetilde{G}$ be the $1$-skeleton of the universal cover of $X_G$.
    Since each $X_{B_i}$ is simply connected, its inverse image in the universal cover is a disjoint union of copies of $X_{B_i}$.
    Since $q$ induces an isomorphism on fundamental groups, the universal cover of $X_G$ is the pullback of the universal cover of $\Gamma$ along $q$.
    Thus these copies are joined by edges according to the universal covering tree of $\Gamma$.

    Any finite subgraph of $\widetilde{G}$, together with a chosen vertex $\widetilde{b}$, is contained in a finite subgraph $U$ consisting of copies of the $B_i$ joined by edges according to a finite subtree.
    If $U$ consists of more than one copy, we can choose a copy $P$ not containing $\widetilde{b}$ and joined to the rest of $U$ by a single edge $uv$, with $u\in V_P$.
    By condition (2), $P$ can be discretely contracted to $u$ while fixing $u$ and all vertices outside $P$.
    Mapping all vertices of $P$ to $v$ in one further step gives a discrete deformation retraction onto $U\setminus P$.
    Repeating this procedure leaves only the copy containing $\widetilde{b}$, which can be discretely contracted to $\widetilde{b}$ relative to $\{\widetilde{b}\}$ by condition (2).
    Thus $U$ admits a discrete contraction relative to $\{\widetilde{b}\}$.

    Now let $n\geq2$ and consider a graph map $f:(I_m^{\cart n},\partial I_m^{\cart n})\longrightarrow(G,b)$ representing an element of $A_n(G,b)$.
    By the same lifting argument as in the proof of Proposition~\ref{NPC}, $f$ lifts to a graph map $\widetilde{f}:(I_m^{\cart n},\partial I_m^{\cart n})\longrightarrow(\widetilde{G},\widetilde{b})$.
    The image of $\widetilde{f}$ is finite and hence is contained in a finite subgraph $U$ admitting a discrete contraction $H:U\cart I_\ell\to U$ relative to $\{\widetilde{b}\}$.
    Let $p:\widetilde{G}\to G$ be the covering projection.
    Then the composition
    \begin{equation*}
        I_m^{\cart n}\cart I_\ell\xrightarrow{\widetilde{f}\cart\id}
        U\cart I_\ell\xrightarrow{H}U\xrightarrow{p|_U}G
    \end{equation*}
    gives a based discrete null-homotopy of $f$.
    Thus $A_n(G,b)=0$ for every $n\geq2$.
\end{proof}
\subsection{The rank-three case}\label{rank-three}
In rank three, both the homotopy type of the Boolean cube complex and the discrete fundamental group of the tope graph can be described in terms of the intersection lattice.
To this end, we first give a description of the Boolean cube complex in terms of zonotopes that is valid in arbitrary rank.

Let $\A$ be a central real hyperplane arrangement.
The zonotope associated with $\A$ is defined by
\begin{equation*}
    Z(\A)=\sum_{H\in\A}[-\alpha_H,\alpha_H]\subseteq V^*.
\end{equation*}
By the duality between hyperplane arrangements and zonotopes~\cite{Bjorner1999}, the chambers of $\A$ correspond to the vertices of $Z(\A)$, and the tope graph $G(\A)$ is isomorphic to the $1$-skeleton of $Z(\A)$.

For $x\in V$, let $Z_x$ denote the face of $Z(\A)$ on which evaluation at $x$ attains its maximum, and put
\begin{equation*}
    S_x=\{H\in\A\mid\alpha_H(x)=0\}.
\end{equation*}
We call $Z_x$ a \emph{Boolean face} if the defining forms $\{\alpha_H\mid H\in S_x\}$ are linearly independent.

\begin{lemma}\label{boolean-zonotope}
    The Boolean cube complex $K(\A)$ is combinatorially isomorphic to the subcomplex of $Z(\A)$ consisting of all Boolean faces.
\end{lemma}
\begin{proof}
    Let $S\subseteq\A$ and $\eps\in\{+,-\}^{\A\setminus S}$.
    Consider the coordinate cube of $[0,1]^\A$ whose coordinates outside $S$ are fixed by $\eps$.

    Suppose that this cube belongs to $K(\A)$.
    Put
    \begin{equation*}
        U=\bigcap_{H\in\A\setminus S}H^{\eps_H}
    \end{equation*}
    and consider the linear map
    \begin{equation*}
        p_S:V\longrightarrow\R^S,\qquad x\longmapsto(\alpha_H(x))_{H\in S}.
    \end{equation*}
    Since every sign vector extending $\eps$ is a tope, the convex set $p_S(U)$ meets every open orthant of $\R^S$.
    By the hyperplane separation theorem, the origin lies in the interior of $p_S(U)$.
    Hence $p_S$ is surjective, and there exists $x\in U$ such that $p_S(x)=0$.
    In particular, $S_x=S$, and the corresponding face
    \begin{equation*}
        Z_x=\sum_{H\in\A\setminus S}\eps_H\alpha_H+\sum_{H\in S}[-\alpha_H,\alpha_H]
    \end{equation*}
    is Boolean.
    Its vertices correspond precisely to the topes extending $\eps$, where the signs are regarded as elements of $\{1,-1\}$ in the above expression.

    Conversely, let $Z_x$ be a Boolean face.
    The linear independence of the defining forms indexed by $S_x$ allows us to realize every sign pattern on $S_x$ by small perturbations of $x$, while preserving the signs outside $S_x$.
    Hence the corresponding coordinate cube belongs to $K(\A)$.

    These correspondences preserve face inclusions, proving the assertion.
\end{proof}

We now specialize to arrangements of rank three.
\begin{proposition}\label{prop:rank-three}
    Let $\A$ be a central real hyperplane arrangement of rank three, and let
    \begin{equation*}
        t(\A)=\#\{X\in L(\A)\mid\codim(X)=2,\ |\A_X|\geq3\}.
    \end{equation*}
    Then
    \begin{equation*}
        K(\A)\simeq
        \begin{cases}
            *,                                        & \text{if $\A$ is Boolean},                   \\
            S^2,                                      & \text{if $\A$ is not Boolean and $t(\A)=0$}, \\
            \displaystyle\bigvee_{j=1}^{2t(\A)-1}S^1, & \text{if $t(\A)\geq1$}.
        \end{cases}
    \end{equation*}
    In particular, for every base vertex $b$ of $G(\A)$,
    \begin{equation*}
        A_1(G(\A),b)\cong F_{\max\{2t(\A)-1,0\}}.
    \end{equation*}
\end{proposition}

\begin{proof}
    Since $G(\A)$ is an induced subgraph of a hypercube, it is triangle-free, and every simple $4$-cycle bounds a square of $K(\A)$.
    By Proposition~\ref{prop:discrete-fundamental-group},
    we have
    \begin{equation*}
        A_1(G(\A),b)\cong\pi_1(K(\A),b).
    \end{equation*}
    It therefore suffices to determine the homotopy type of $K(\A)$.

    Since essentialization preserves the tope graph and the Boolean cube complex, we may assume that $V=\R^3$.
    If $\A$ is Boolean, then $K(\A)$ is a $3$-cube and hence contractible.

    Suppose that $\A$ is not Boolean.
    In this case, $Z(\A)$ itself is not a Boolean face.
    By Lemma~\ref{boolean-zonotope}, $K(\A)$ is combinatorially isomorphic to the subcomplex of $\partial Z(\A)$ consisting of its vertices, edges, and quadrilateral faces.

    For each $X\in L(\A)$ of codimension two, choose a nonzero vector $x\in X$.
    Since $V=\R^3$, we have $S_x=S_{-x}=\A_X$.
    The corresponding faces $Z_x$ and $Z_{-x}$ are opposite polygonal faces, each of which is a translate of the two-dimensional zonotope
    \begin{equation*}
        \sum_{H\in\A_X}[-\alpha_H,\alpha_H].
    \end{equation*}
    This zonotope has $2|\A_X|$ edges, and every two-dimensional face of $Z(\A)$ arises in this way.
    Such a face is Boolean if and only if $|\A_X|=2$.
    Thus $K(\A)$ is homeomorphic to the space obtained from $\partial Z(\A)\cong S^2$ by removing the interiors of $2t(\A)$ polygonal faces.

    If $t(\A)=0$, then $K(\A)\cong S^2$.
    Otherwise, choosing an interior point $p_i$ in each of the removed faces and radially retracting each punctured face onto its boundary, we obtain
    \begin{equation*}
        K(\A)\simeq S^2\setminus\{p_1,\dots,p_{2t(\A)}\}\simeq\bigvee_{j=1}^{2t(\A)-1}S^1.
    \end{equation*}
    The formula for $A_1(G(\A),b)$ follows.
\end{proof}

In particular, for central real hyperplane arrangements of rank three, both the homotopy type of the Boolean cube complex and the discrete fundamental group of the tope graph are determined by the intersection lattice.

Although Proposition~\ref{prop:rank-three} determines the discrete fundamental group, it does not determine the higher discrete homotopy groups.
The following example shows that discrete asphericity does not imply non-positive curvature of the Boolean cube complex.
\begin{example}\label{disasph-not-NPC}
    Let $\A_*$ be the arrangement in $\R^3$ defined by the following seven hyperplanes, in this order:
    \begin{equation*}
        x=0,\quad y=0,\quad x-y=0,\quad z=0,\quad x+y+z=0,\quad 2x+z=0,\quad 2x+y+z=0.
    \end{equation*}
    The tope graph $G(\A_*)$ is discretely aspherical, whereas $K(\A_*)$ is not non-positively curved.
    More precisely, for every base vertex $b$,
    \begin{equation*}
        A_1(G(\A_*),b)\cong F_9,\qquad A_n(G(\A_*),b)=0\quad\text{for all }n\geq2.
    \end{equation*}
    Moreover,
    \begin{equation*}
        K(\A_*)\simeq |N_1G(\A_*)|\simeq\bigvee_{j=1}^{9}S^1.
    \end{equation*}

    \begin{figure}[htbp]
        \centering
        \begin{tikzpicture}[x=1mm,y=1mm,line cap=round,line join=round,
                font=\fontsize{7.5}{9}\selectfont]
            \definecolor{pieceblue}{HTML}{336CB5}
            \definecolor{pieceorange}{HTML}{D9915C}
            \definecolor{piecegreen}{HTML}{59A96A}
            \definecolor{piecepink}{HTML}{CC6B9D}
            \definecolor{singlegray}{HTML}{7C7C7C}
            \definecolor{joining}{HTML}{505050}
            \definecolor{linegray}{HTML}{414141}
            \definecolor{emphasisblue}{HTML}{204B80}
            \begin{scope}[xshift=38.3mm,yshift=30mm,x=7.5mm,y=7.5mm]
                % Chamber 0.
                \fill[pieceblue,opacity=0.14] (-1.0000000,-2.2000000) -- (0.0000000,-2.2000000) -- (0.0000000,0.0000000) -- (-1.0000000,0.0000000) -- cycle;
                % Chamber 2.
                \fill[pieceblue,opacity=0.14] (0.0000000,-2.2000000) -- (3.2000000,-2.2000000) -- (1.0000000,0.0000000) -- (0.0000000,0.0000000) -- cycle;
                % Chamber 4.
                \fill[pieceblue,opacity=0.14] (-3.2000000,-2.2000000) -- (-1.0000000,-2.2000000) -- (-1.0000000,0.0000000) -- (-3.2000000,0.0000000) -- cycle;
                % Chamber 8.
                \fill[pieceblue,opacity=0.14] (0.0000000,0.0000000) -- (0.0000000,1.0000000) -- (-1.0000000,2.0000000) -- (-1.0000000,0.0000000) -- cycle;
                % Chamber 10.
                \fill[pieceblue,opacity=0.29] (0.0000000,1.0000000) -- (0.0000000,0.0000000) -- (1.0000000,0.0000000) -- cycle;
                % Chamber 12.
                \fill[pieceblue,opacity=0.14] (-1.0000000,0.0000000) -- (-1.0000000,2.0000000) -- (-3.2000000,2.0000000) -- (-3.2000000,0.0000000) -- cycle;
                % Chamber 18.
                \fill[pieceblue,opacity=0.14] (3.2000000,-2.2000000) -- (3.6000000,-2.2000000) -- (3.6000000,-1.6000000) -- (2.0000000,0.0000000) -- (1.0000000,0.0000000) -- cycle;
                % Chamber 24.
                \fill[pieceblue,opacity=0.14] (0.0000000,1.0000000) -- (0.0000000,2.0000000) -- (-1.0000000,2.0000000) -- cycle;
                % Chamber 26.
                \fill[pieceblue,opacity=0.14] (0.0000000,2.0000000) -- (0.0000000,1.0000000) -- (1.0000000,0.0000000) -- (2.0000000,0.0000000) -- cycle;
                % Chamber 44.
                \fill[singlegray,opacity=0.12] (-1.0000000,2.0000000) -- (-3.2000000,4.2000000) -- (-3.2000000,2.0000000) -- cycle;
                % Chamber 56.
                \fill[piecegreen,opacity=0.23] (0.0000000,2.0000000) -- (-1.0000000,3.0000000) -- (-1.0000000,2.0000000) -- cycle;
                % Chamber 60.
                \fill[piecegreen,opacity=0.23] (-1.0000000,2.0000000) -- (-1.0000000,3.0000000) -- (-3.2000000,5.2000000) -- (-3.2000000,4.2000000) -- cycle;
                % Chamber 82.
                \fill[pieceblue,opacity=0.14] (3.6000000,-1.6000000) -- (3.6000000,0.0000000) -- (2.0000000,0.0000000) -- cycle;
                % Chamber 90.
                \fill[pieceblue,opacity=0.14] (3.6000000,0.0000000) -- (3.6000000,2.0000000) -- (0.0000000,2.0000000) -- (2.0000000,0.0000000) -- cycle;
                % Chamber 120.
                \fill[piecegreen,opacity=0.23] (0.0000000,2.0000000) -- (0.0000000,5.5000000) -- (-1.0000000,5.5000000) -- (-1.0000000,3.0000000) -- cycle;
                % Chamber 122.
                \fill[singlegray,opacity=0.12] (3.6000000,2.0000000) -- (3.6000000,5.5000000) -- (0.0000000,5.5000000) -- (0.0000000,2.0000000) -- cycle;
                % Chamber 124.
                \fill[piecegreen,opacity=0.23] (-1.0000000,3.0000000) -- (-1.0000000,5.5000000) -- (-3.2000000,5.5000000) -- (-3.2000000,5.2000000) -- cycle;
                \draw[linegray,line width=.45pt] (0.0000000,-2.2000000) -- (0.0000000,5.5000000);
                \draw[linegray,line width=.45pt] (-1.0000000,-2.2000000) -- (-1.0000000,5.5000000);
                \draw[linegray,line width=.45pt] (-3.2000000,0.0000000) -- (3.6000000,0.0000000);
                \draw[linegray,line width=.45pt] (-3.2000000,4.2000000) -- (3.2000000,-2.2000000);
                \draw[linegray,line width=.45pt] (-3.2000000,2.0000000) -- (3.6000000,2.0000000);
                \draw[linegray,line width=.45pt] (-3.2000000,5.2000000) -- (3.6000000,-1.6000000);
                % The three walls of chamber 10.
                \draw[emphasisblue,line width=.75pt] (0,0) -- (1,0) -- (0,1) -- cycle;
                \node[inner sep=0pt] at (-0.5000000,-1.1000000) {$0$};
                \node[inner sep=0pt] at (1.1460317,-1.2920635) {$2$};
                \node[inner sep=0pt] at (-2.1000000,-1.1000000) {$4$};
                \node[inner sep=0pt] at (-0.5555556,0.7777778) {$8$};
                \node[draw=emphasisblue,circle,line width=.45pt,inner sep=.55pt,text=emphasisblue,font=\fontsize{7.2}{8.5}\selectfont] at (0.2928932,0.2928932) {$10$};
                \node[inner sep=0pt] at (-2.1000000,1.0000000) {$12$};
                \node[inner sep=0pt] at (2.4930693,-1.0198020) {$18$};
                \node[inner sep=0pt] at (-0.3333333,1.6666667) {$24$};
                \node[inner sep=0pt] at (0.7777778,0.7777778) {$26$};
                \node[inner sep=0pt] at (-2.4666667,2.7333333) {$44$};
                \node[inner sep=0pt] at (-0.6666667,2.3333333) {$56$};
                \node[inner sep=0pt] at (-2.1000000,3.6000000) {$60$};
                \node[inner sep=0pt] at (3.0666667,-0.5333333) {$82$};
                \node[inner sep=0pt] at (2.2358974,1.1282051) {$90$};
                \node[inner sep=0pt] at (-0.4722222,3.9861111) {$120$};
                \node[inner sep=0pt] at (1.8000000,3.7500000) {$122$};
                \node[inner sep=0pt] at (-1.8119048,4.6559524) {$124$};
                % Equation labels sit outside the crop; there is no boundary frame.
                \node[above=2.3pt] at (-1.2,5.5) {$y=-1$};
                \node[above=2.3pt] at (.2,5.5) {$y=0$};
                \node[right=2.7pt] at (3.6,0) {$z=0$};
                \node[right=2.7pt] at (3.6,2) {$z=2$};
                \node[left=2.7pt] at (-3.2,4.2) {$y+z=1$};
                \node[left=2.7pt] at (-3.2,5.2) {$y+z=2$};
                % Coordinate orientation; these short arrows are not arrangement lines.
                \draw[->,line width=.5pt] (-3.90,-2.80) -- (-3.28,-2.80);
                \draw[->,line width=.5pt] (-3.90,-2.80) -- (-3.90,-2.18);
                \node[right=1.3pt,inner sep=0pt] at (-3.28,-2.80) {$y$};
                \node[above=1.3pt,inner sep=0pt] at (-3.90,-2.18) {$z$};
            \end{scope}
            \begin{scope}[xshift=65mm,yshift=77.9mm,x=.12mm,y=-.12mm,
                    font=\fontsize{7.2}{8.7}\selectfont]
                \coordinate (v0) at (617.5847,528.7827);
                \coordinate (v2) at (414.2703,526.2819);
                \coordinate (v3) at (378.4205,540.4644);
                \coordinate (v4) at (736.0000,540.5795);
                \coordinate (v5) at (700.1502,554.7620);
                \coordinate (v7) at (496.8358,552.2612);
                \coordinate (v8) at (617.5847,322.8347);
                \coordinate (v10) at (414.2703,320.3340);
                \coordinate (v12) at (736.0000,334.6316);
                \coordinate (v18) at (276.1888,414.1223);
                \coordinate (v24) at (479.5032,210.6751);
                \coordinate (v26) at (276.1888,208.1744);
                \coordinate (v37) at (668.0852,475.3445);
                \coordinate (v44) at (703.9350,255.2141);
                \coordinate (v45) at (668.0852,269.3966);
                \coordinate (v56) at (447.4381,131.2576);
                \coordinate (v60) at (565.8535,143.0545);
                \coordinate (v67) at (266.1465,466.9455);
                \coordinate (v71) at (384.5619,478.7424);
                \coordinate (v82) at (163.9148,340.6034);
                \coordinate (v83) at (128.0650,354.7859);
                \coordinate (v90) at (163.9148,134.6555);
                \coordinate (v101) at (555.8112,401.8256);
                \coordinate (v103) at (352.4968,399.3249);
                \coordinate (v109) at (555.8112,195.8777);
                \coordinate (v115) at (96.0000,275.3684);
                \coordinate (v117) at (417.7297,289.6660);
                \coordinate (v119) at (214.4153,287.1653);
                \coordinate (v120) at (335.1642,57.7388);
                \coordinate (v122) at (131.8498,55.2380);
                \coordinate (v123) at (96.0000,69.4205);
                \coordinate (v124) at (453.5795,69.5356);
                \coordinate (v125) at (417.7297,83.7181);
                \coordinate (v127) at (214.4153,81.2173);
                % Twelve square cells, shaded by the partition.
                \fill[pieceorange,opacity=0.13] (v117) -- (v119) -- (v127) -- (v125) -- cycle;
                \fill[pieceorange,opacity=0.13] (v101) -- (v117) -- (v125) -- (v109) -- cycle;
                \fill[pieceorange,opacity=0.13] (v101) -- (v103) -- (v119) -- (v117) -- cycle;
                \fill[pieceorange,opacity=0.13] (v115) -- (v123) -- (v127) -- (v119) -- cycle;
                \fill[pieceorange,opacity=0.13] (v37) -- (v101) -- (v109) -- (v45) -- cycle;
                \fill[piecegreen,opacity=0.23] (v56) -- (v60) -- (v124) -- (v120) -- cycle;
                \fill[piecepink,opacity=0.23] (v3) -- (v67) -- (v71) -- (v7) -- cycle;
                \fill[pieceblue,opacity=0.15] (v18) -- (v26) -- (v90) -- (v82) -- cycle;
                \fill[pieceblue,opacity=0.15] (v0) -- (v4) -- (v12) -- (v8) -- cycle;
                \fill[pieceblue,opacity=0.29] (v8) -- (v24) -- (v26) -- (v10) -- cycle;
                \fill[pieceblue,opacity=0.29] (v2) -- (v10) -- (v26) -- (v18) -- cycle;
                \fill[pieceblue,opacity=0.29] (v0) -- (v8) -- (v10) -- (v2) -- cycle;
                % Every graph edge, sorted from back to front.
                \draw[pieceorange,line width=0.46pt,opacity=0.68] (v117) -- (v125);
                \draw[pieceorange,line width=0.46pt,opacity=0.68] (v125) -- (v127);
                \draw[pieceorange,line width=0.46pt,opacity=0.68] (v117) -- (v119);
                \draw[pieceorange,line width=0.46pt,opacity=0.68] (v119) -- (v127);
                \draw[pieceorange,line width=0.46pt,opacity=0.68] (v109) -- (v125);
                \draw[pieceorange,line width=0.46pt,opacity=0.68] (v101) -- (v117);
                \draw[joining,line width=0.49pt,opacity=0.85] (v124) -- (v125);
                \draw[pieceorange,line width=0.46pt,opacity=0.68] (v103) -- (v119);
                \draw[pieceorange,line width=0.46pt,opacity=0.68] (v101) -- (v109);
                \draw[pieceorange,line width=0.46pt,opacity=0.68] (v123) -- (v127);
                \draw[pieceorange,line width=0.46pt,opacity=0.68] (v115) -- (v119);
                \draw[pieceorange,line width=0.46pt,opacity=0.68] (v101) -- (v103);
                \draw[pieceorange,line width=0.46pt,opacity=0.68] (v45) -- (v109);
                \draw[pieceorange,line width=0.46pt,opacity=0.68] (v37) -- (v101);
                \draw[pieceorange,line width=0.46pt,opacity=0.68] (v115) -- (v123);
                \draw[joining,line width=0.49pt,opacity=0.85] (v71) -- (v103);
                \draw[pieceorange,line width=0.46pt,opacity=0.68] (v37) -- (v45);
                \draw[piecegreen,line width=0.46pt,opacity=0.88] (v60) -- (v124);
                \draw[piecegreen,line width=0.46pt,opacity=0.88] (v120) -- (v124);
                \draw[joining,line width=0.49pt,opacity=0.85] (v122) -- (v123);
                \draw[joining,line width=0.49pt,opacity=0.85] (v83) -- (v115);
                \draw[joining,line width=0.49pt,opacity=0.85] (v44) -- (v45);
                \draw[joining,line width=0.49pt,opacity=0.85] (v5) -- (v37);
                \draw[joining,line width=0.49pt,opacity=0.85] (v120) -- (v122);
                \draw[joining,line width=0.49pt,opacity=0.85] (v44) -- (v60);
                \draw[piecepink,line width=0.46pt,opacity=0.88] (v7) -- (v71);
                \draw[piecepink,line width=0.46pt,opacity=0.88] (v67) -- (v71);
                \draw[piecegreen,line width=0.46pt,opacity=0.88] (v56) -- (v60);
                \draw[piecegreen,line width=0.46pt,opacity=0.88] (v56) -- (v120);
                \draw[joining,line width=0.49pt,opacity=0.85] (v67) -- (v83);
                \draw[joining,line width=0.49pt,opacity=0.85] (v5) -- (v7);
                \draw[joining,line width=0.49pt,opacity=0.85] (v90) -- (v122);
                \draw[joining,line width=0.49pt,opacity=0.85] (v82) -- (v83);
                \draw[joining,line width=0.49pt,opacity=0.85] (v12) -- (v44);
                \draw[joining,line width=0.49pt,opacity=0.85] (v4) -- (v5);
                \draw[piecepink,line width=0.46pt,opacity=0.88] (v3) -- (v7);
                \draw[piecepink,line width=0.46pt,opacity=0.88] (v3) -- (v67);
                \draw[pieceblue,line width=0.46pt,opacity=0.88] (v82) -- (v90);
                \draw[joining,line width=0.49pt,opacity=0.85] (v24) -- (v56);
                \draw[pieceblue,line width=0.46pt,opacity=0.88] (v4) -- (v12);
                \draw[pieceblue,line width=0.46pt,opacity=0.88] (v26) -- (v90);
                \draw[pieceblue,line width=0.46pt,opacity=0.88] (v18) -- (v82);
                \draw[pieceblue,line width=0.46pt,opacity=0.88] (v24) -- (v26);
                \draw[pieceblue,line width=0.46pt,opacity=0.88] (v8) -- (v12);
                \draw[pieceblue,line width=0.46pt,opacity=0.88] (v0) -- (v4);
                \draw[pieceblue,line width=0.46pt,opacity=0.88] (v18) -- (v26);
                \draw[pieceblue,line width=0.46pt,opacity=0.88] (v8) -- (v24);
                \draw[joining,line width=0.49pt,opacity=0.85] (v2) -- (v3);
                \draw[pieceblue,line width=0.46pt,opacity=0.88] (v10) -- (v26);
                \draw[pieceblue,line width=0.46pt,opacity=0.88] (v2) -- (v18);
                \draw[pieceblue,line width=0.46pt,opacity=0.88] (v0) -- (v8);
                \draw[pieceblue,line width=0.46pt,opacity=0.88] (v8) -- (v10);
                \draw[pieceblue,line width=0.46pt,opacity=0.88] (v0) -- (v2);
                \draw[pieceblue,line width=0.46pt,opacity=0.88] (v2) -- (v10);
                % The three edge germs responsible for the nonflag link.
                \draw[emphasisblue,line width=.85pt] (v10) -- (v2);
                \draw[emphasisblue,line width=.85pt] (v10) -- (v8);
                \draw[emphasisblue,line width=.85pt] (v10) -- (v26);
                % True vertices are marked; projection crossings are unmarked.
                \filldraw[fill=pieceorange,draw=white,line width=.26pt] (v125) circle[radius=1.35pt];
                \filldraw[fill=pieceorange,draw=white,line width=.26pt] (v117) circle[radius=1.35pt];
                \filldraw[fill=pieceorange,draw=white,line width=.26pt] (v127) circle[radius=1.35pt];
                \filldraw[fill=pieceorange,draw=white,line width=.26pt] (v119) circle[radius=1.35pt];
                \filldraw[fill=pieceorange,draw=white,line width=.26pt] (v109) circle[radius=1.35pt];
                \filldraw[fill=pieceorange,draw=white,line width=.26pt] (v101) circle[radius=1.35pt];
                \filldraw[fill=pieceorange,draw=white,line width=.26pt] (v103) circle[radius=1.35pt];
                \filldraw[fill=piecegreen,draw=white,line width=.26pt] (v124) circle[radius=1.35pt];
                \filldraw[fill=pieceorange,draw=white,line width=.26pt] (v123) circle[radius=1.35pt];
                \filldraw[fill=pieceorange,draw=white,line width=.26pt] (v115) circle[radius=1.35pt];
                \filldraw[fill=pieceorange,draw=white,line width=.26pt] (v45) circle[radius=1.35pt];
                \filldraw[fill=pieceorange,draw=white,line width=.26pt] (v37) circle[radius=1.35pt];
                \filldraw[fill=piecepink,draw=white,line width=.26pt] (v71) circle[radius=1.35pt];
                \filldraw[fill=piecegreen,draw=white,line width=.26pt] (v60) circle[radius=1.35pt];
                \filldraw[fill=piecegreen,draw=white,line width=.26pt] (v120) circle[radius=1.35pt];
                \filldraw[fill=singlegray,draw=white,line width=.26pt] (v83) circle[radius=1.5pt];
                \filldraw[fill=singlegray,draw=white,line width=.26pt] (v122) circle[radius=1.5pt];
                \filldraw[fill=singlegray,draw=white,line width=.26pt] (v5) circle[radius=1.5pt];
                \filldraw[fill=singlegray,draw=white,line width=.26pt] (v44) circle[radius=1.5pt];
                \filldraw[fill=piecepink,draw=white,line width=.26pt] (v7) circle[radius=1.35pt];
                \filldraw[fill=piecepink,draw=white,line width=.26pt] (v67) circle[radius=1.35pt];
                \filldraw[fill=piecegreen,draw=white,line width=.26pt] (v56) circle[radius=1.35pt];
                \filldraw[fill=pieceblue,draw=white,line width=.26pt] (v90) circle[radius=1.35pt];
                \filldraw[fill=pieceblue,draw=white,line width=.26pt] (v82) circle[radius=1.35pt];
                \filldraw[fill=pieceblue,draw=white,line width=.26pt] (v12) circle[radius=1.35pt];
                \filldraw[fill=pieceblue,draw=white,line width=.26pt] (v4) circle[radius=1.35pt];
                \filldraw[fill=piecepink,draw=white,line width=.26pt] (v3) circle[radius=1.35pt];
                \filldraw[fill=pieceblue,draw=white,line width=.26pt] (v24) circle[radius=1.35pt];
                \filldraw[fill=pieceblue,draw=white,line width=.26pt] (v26) circle[radius=1.35pt];
                \filldraw[fill=pieceblue,draw=white,line width=.26pt] (v18) circle[radius=1.35pt];
                \filldraw[fill=pieceblue,draw=white,line width=.26pt] (v8) circle[radius=1.35pt];
                \filldraw[fill=pieceblue,draw=white,line width=.26pt] (v0) circle[radius=1.35pt];
                \filldraw[fill=pieceblue,draw=white,line width=.26pt] (v2) circle[radius=1.35pt];
                \filldraw[fill=pieceblue,draw=black,line width=.65pt] (v10) circle[radius=2.45pt];
                \node[anchor=east,font=\fontsize{8}{9.2}\selectfont,inner sep=.7pt] at (397.270,338.334) {$v=10$};
                \node[anchor=west,inner sep=.5pt] at (422.270,563.282) {$2$};
                \node[anchor=west,inner sep=.5pt] at (629.585,307.835) {$8$};
                \node[anchor=east,inner sep=.5pt] at (264.189,192.174) {$26$};
                \node[anchor=west,inner sep=.5pt] at (629.585,512.783) {$0$};
                \node[anchor=east,inner sep=.5pt] at (264.189,430.122) {$18$};
                \node[anchor=west,inner sep=.5pt] at (491.503,194.675) {$24$};
                \node[anchor=south,inner sep=.5pt] at (131.850,37.238) {$122$};
                \node[anchor=east,inner sep=.5pt] at (115.065,367.786) {$83$};
                \node[anchor=west,inner sep=.5pt] at (716.935,241.214) {$44$};
                \node[anchor=west,inner sep=.5pt] at (710.150,574.762) {$5$};
                % Direct piece names and the two squares attached to the core of B.
                \node[font=\fontsize{9}{10.5}\selectfont,text=emphasisblue] at (526,443) {$B$};
                \node[font=\fontsize{9}{10.5}\selectfont,text=pieceorange!70!black] at (309,120) {$\overline B$};
                \node[font=\fontsize{8.5}{10}\selectfont,text=piecegreen!65!black] at (451,100) {$R$};
                \node[font=\fontsize{8.5}{10}\selectfont,text=piecepink!65!black] at (354,510) {$\overline R$};
                \node[text=emphasisblue] at (695,423) {$Q_a$};
                \node[text=emphasisblue] at (196,245) {$Q_b$};

            \end{scope}
            % One shared legend, with each gray singleton specified separately.
            \node[anchor=west,inner sep=0pt] at (17,0) {Partition:};
            \fill[pieceblue,opacity=.32] (35,-1.1) rectangle (38,1.1);
            \node[anchor=west,inner sep=0pt] at (39.5,0) {$B$};
            \fill[pieceorange,opacity=.32] (48,-1.1) rectangle (51,1.1);
            \node[anchor=west,inner sep=0pt] at (52.5,0) {$\overline B$};
            \fill[piecegreen,opacity=.32] (62,-1.1) rectangle (65,1.1);
            \node[anchor=west,inner sep=0pt] at (66.5,0) {$R$};
            \fill[piecepink,opacity=.32] (76,-1.1) rectangle (79,1.1);
            \node[anchor=west,inner sep=0pt] at (80.5,0) {$\overline R$};
            \fill[singlegray,opacity=.30] (90,-1.1) rectangle (93,1.1);
            \node[anchor=west,inner sep=0pt] at (94.5,0)
            {$\{5\},\ \{44\},\ \{83\},\ \{122\}$};
        \end{tikzpicture}\caption{Left: deconing of $\A_*$ at $\{x=-1\}$. Right: $K(\A_*)$ with the indicated partition of its vertex set.}\label{fig:disaph-not-NPC}
    \end{figure}
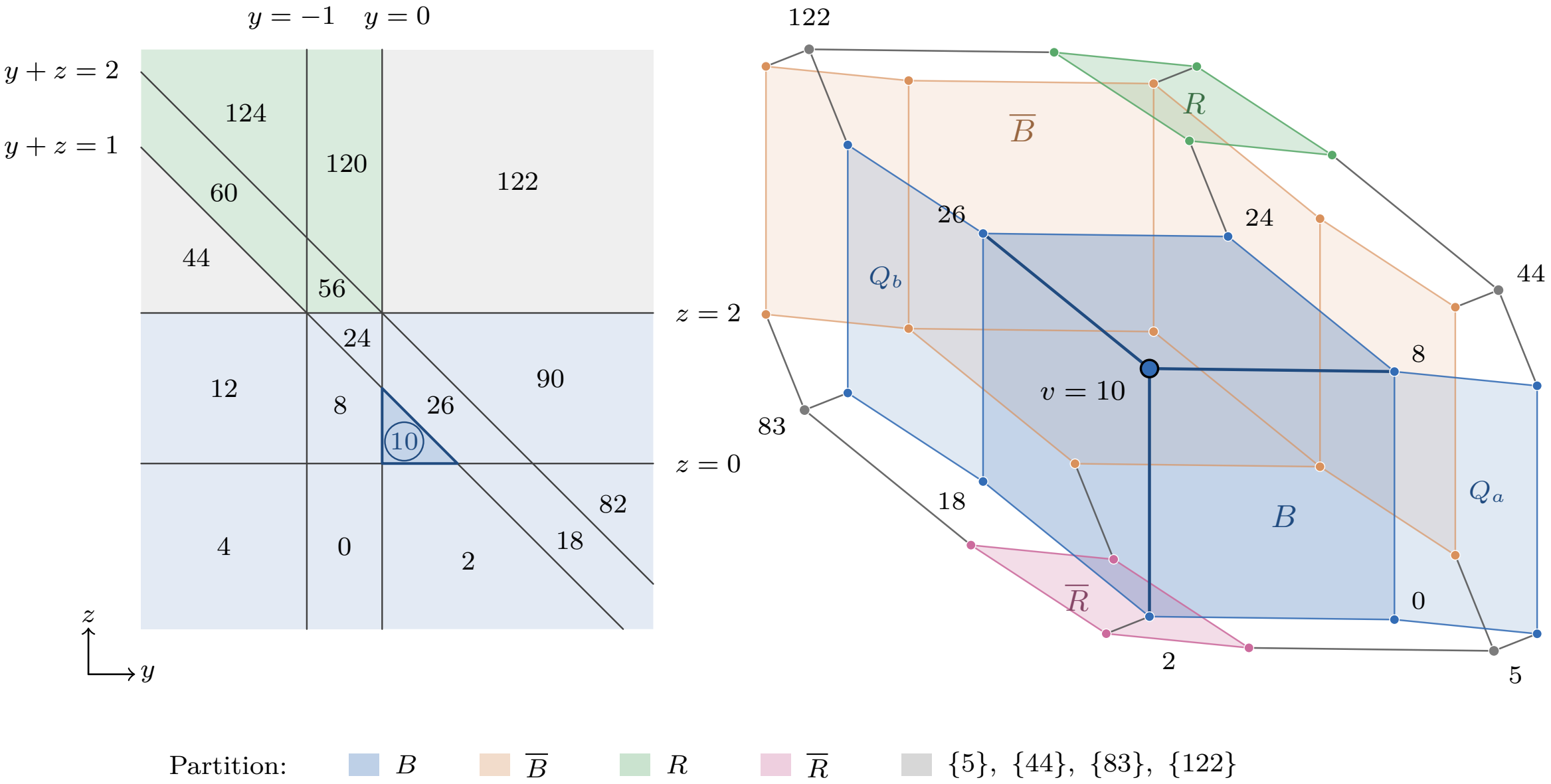

    \emph{Topes.}
    Write $\alpha_1,\dots,\alpha_7$ for the defining forms in the order given above.
    Define a labeling map $\lambda:\{+,-\}^7\longrightarrow\{0,1,\dots,2^7-1\}$ by
    \begin{equation*}
        \lambda(\varepsilon)=\sum_{\{i\mid\varepsilon_i=+\}}2^{i-1}.
    \end{equation*}
    In the $7$-bit binary representation of $\lambda(\varepsilon)$, the $i$-th bit from the right is $1$ if $\varepsilon_i=+$ and $0$ otherwise.
    Note that $\lambda(-\varepsilon)=2^7-1-\lambda(\varepsilon)=127-\lambda(\varepsilon)$.
    Moreover, two topes $\varepsilon$ and $\varepsilon'$ are adjacent if and only if the binary representations of $\lambda(\varepsilon)$ and $\lambda(\varepsilon')$ differ in exactly one bit.
    Every chamber contained in $x<0$ meets the plane $x=-1$.
    The deconing of $\A_*$ on $\{x=-1\}$ consists of the six lines (see Figure~\ref{fig:disaph-not-NPC} left)
    \begin{equation*}
        y=0,\quad y=-1,\quad z=0,\quad z=2,\quad y+z=1,\quad y+z=2.
    \end{equation*}

    For fixed $y$, ordering the four thresholds $0$, $1-y$, $2$, and $2-y$ for $z$ gives the following table.
    Each row lists the labels of the successive topes as $z$ increases:
    \begin{equation*}
        \begin{array}{c|ccccc}
            \text{Range of }y
                   & \multicolumn{5}{c}{\text{Tope labels}}                      \\
            \hline
            y<-1   & 4                                      & 12 & 44 & 60 & 124 \\
            -1<y<0 & 0                                      & 8  & 24 & 56 & 120 \\
            0<y<1  & 2                                      & 10 & 26 & 90 & 122 \\
            1<y<2  & 2                                      & 18 & 26 & 90 & 122 \\
            2<y    & 2                                      & 18 & 82 & 90 & 122
        \end{array}
    \end{equation*}
    Every chamber contained in $x<0$ meets one of these open ranges.
    Thus the table gives all $17$ topes on this side.
    Together with their antipodes, they give the $34$ vertices of $G(\A_*)$.

    \emph{Failure of non-positive curvature.}
    Consider the tope
    \begin{equation*}
        v=(-,+,-,+,-,-,-),\qquad \lambda(v)=10,
    \end{equation*}
    and let $J=\{2,4,5\}$.
    The labels of the sign vectors obtained from $v$ by reversing one coordinate in $J$ are $8$, $2$, and $26$, while those obtained by reversing two coordinates in $J$ are $0$, $24$, and $18$.
    Since all these labels occur in the table, the three directions indexed by $J$ determine a clique in the link $\Lk_{K(\A_*)}(v)$ (see Figure~\ref{fig:disaph-not-NPC} right).
    However,
    \begin{equation*}
        v^J=(-,-,-,-,+,-,-)
    \end{equation*}
    is not a tope, since $x,y,z<0$ implies
    $x+y+z<0$.
    Thus the clique does not span a simplex.
    Hence $\Lk_{K(\A_*)}(v)$ is not a flag complex, and $K(\A_*)$ is not non-positively curved by Gromov's link condition.

    \emph{Decomposition of the tope graph.}
    To apply Lemma~\ref{lem:contractible-pieces}, we group the vertices so that every simple $4$-cycle is contained in a single part.
    Let $B$ and $R$ be the induced subgraphs of $G(\A_*)$ on the vertex sets
    \begin{align*}
        V_B & =\{0,2,4,8,10,12,18,24,26,82,90\}, \\
        V_R & =\{56,60,120,124\},
    \end{align*}
    respectively.
    Let $\overline{B}$ and $\overline{R}$ denote their antipodal copies.
    These four subgraphs, together with the four singleton subgraphs on the vertices $5$, $44$, $83$, and $122$, give a partition of $V_{G(\A_*)}$ into eight parts (see Figure~\ref{fig:disaph-not-NPC} right).

    Comparing the binary labels, the five simple $4$-cycles of $B$ have vertex sets
    \begin{equation*}
        \begin{gathered}
            \{0,2,8,10\},\quad
            \{2,10,18,26\},\quad
            \{8,10,24,26\},\\
            \{0,4,8,12\},\quad
            \{18,26,82,90\}.
        \end{gathered}
    \end{equation*}
    Their antipodes give the five simple $4$-cycles of $\overline{B}$.
    Each of $R$ and $\overline{R}$ is a simple $4$-cycle.
    These are all the simple $4$-cycles of $G(\A_*)$.
    Moreover, the edges joining distinct parts are precisely
    \begin{equation*}
        \begin{array}{llll}
            (2,3)    & (4,5)     & (5,7)     & (5,37)     \\
            (12,44)  & (24,56)   & (44,45)   & (44,60)    \\
            (67,83)  & (71,103)  & (82,83)   & (83,115)   \\
            (90,122) & (120,122) & (122,123) & (124,125).
        \end{array}
    \end{equation*}
    In particular, every simple $4$-cycle is contained in one of the eight parts, and there are $16$ edges joining distinct parts.

    \emph{Discrete contractions of the pieces.}
    Let $C$ be the induced subgraph of $B$ on $V_C=\{0,2,8,10,18,24,26\}$.
    Reversing the second and fourth sign coordinates and retaining coordinates $2$, $4$, and $5$ identifies $C$ with the graph obtained from $I_1^{\cart 3}$ by deleting the vertex $(1,1,1)$.
    The graph $B$ is obtained from $C$ by attaching two square subgraphs $Q_a$ and $Q_b$ with $V_{Q_a}=\{0,4,8,12\}$, $V_{Q_b}=\{18,26,82,90\}$ along the edges $E_a=\{0,8\}$ and $E_b=\{18,26\}$, respectively.
    There are no other edges between these subgraphs.
    Figure~\ref{fig:contractible-piece} illustrates this decomposition.

    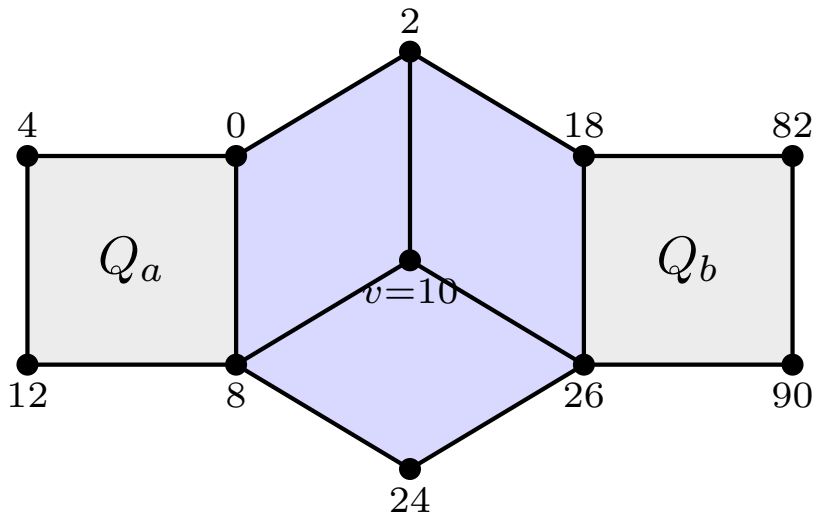
\begin{figure}[htbp]
        \centering
        \begin{tikzpicture}[scale=1.15]
            \coordinate (v0)  at (-1,0.6);
            \coordinate (v2)  at (0,1.2);
            \coordinate (v8)  at (-1,-0.6);
            \coordinate (v10) at (0,0);
            \coordinate (v18) at (1,0.6);
            \coordinate (v24) at (0,-1.2);
            \coordinate (v26) at (1,-0.6);
            \coordinate (v4)  at (-2.2,0.6);
            \coordinate (v12) at (-2.2,-0.6);
            \coordinate (v82) at (2.2,0.6);
            \coordinate (v90) at (2.2,-0.6);

            \fill[blue!15]
            (v2)--(v0)--(v8)--(v10)--cycle;
            \fill[blue!15]
            (v2)--(v18)--(v26)--(v10)--cycle;
            \fill[blue!15]
            (v10)--(v8)--(v24)--(v26)--cycle;
            \fill[gray!15]
            (v4)--(v0)--(v8)--(v12)--cycle;
            \fill[gray!15]
            (v18)--(v82)--(v90)--(v26)--cycle;

            \draw[thick]
            (v2)--(v0)--(v8)--(v24)
            --(v26)--(v18)--cycle;
            \draw[thick]
            (v2)--(v10)--(v8)
            (v10)--(v26);
            \draw[thick]
            (v0)--(v4)--(v12)--(v8)
            (v18)--(v82)--(v90)--(v26);

            \foreach \i in {0,2,4,8,10,12,18,24,26,82,90}{
                    \fill (v\i) circle (1.8pt);
                }

            \foreach \i in {0,2,4,18,82}{
                    \node[above] at (v\i) {\(\scriptstyle \i\)};
                }
            \foreach \i in {8,12,24,26,90}{
                    \node[below] at (v\i) {\(\scriptstyle \i\)};
                }

            \node[below] at (v10) {\(\scriptstyle v=10\)};
            \node at (-1.6,0) {\(Q_a\)};
            \node at (1.6,0) {\(Q_b\)};
        \end{tikzpicture}
        \caption{The subgraph $B$ with its squares shaded.
            The three blue squares correspond to $C$, while the two gray squares are attached along $E_a$ and $E_b$.}
        \label{fig:contractible-piece}
    \end{figure}
    A coordinate face of $I_1^{\cart d}$ is the induced subgraph obtained by fixing some coordinates to $0$ or $1$.
    Observe that the graph $I_1^{\cart d}\setminus\{(1,\dots,1)\}$ admits a discrete deformation retraction onto any coordinate face $F$ contained in it.
    Indeed, first set the coordinates fixed to $0$ on $F$ equal to $0$, one at a time, and then set the coordinates fixed to $1$ on $F$ equal to $1$.
    Since $F$ does not contain $(1,\dots,1)$, at least one coordinate is fixed to $0$ on $F$.
    Hence none of the intermediate maps takes a vertex to $(1,\dots,1)$.
    Each intermediate map is a graph map, consecutive values are equal or adjacent, and $F$ is fixed throughout.

    For every $b\in V_B$, a discrete contraction of $B$ relative to $\{b\}$ is constructed as follows.
    \begin{enumerate}[label=(\roman*)]
        \item If $b\in V_C$, first retract $Q_a$ and $Q_b$ onto $E_a$ and $E_b$, respectively, and then contract $C$ to $b$.
        \item If $b\in V_{Q_a}\setminus V_C$, first retract $Q_b$ onto $E_b$.
              Then retract $C$ onto $E_a$ while fixing $Q_a$, and finally contract $Q_a$ to $b$.
        \item If $b\in V_{Q_b}\setminus V_C$, interchange the roles of $Q_a$ and $Q_b$ in the preceding construction.
    \end{enumerate}
    Thus $B$ and $\overline{B}$ satisfy condition (2) of Lemma~\ref{lem:contractible-pieces}.
    Since squares admit discrete contractions relative to any of their vertices, the same holds for $R$ and $\overline{R}$.
    The singleton subgraphs satisfy this condition trivially.

    \emph{Discrete asphericity and homotopy type.}
    Since $G(\A_*)$ is a connected subgraph of the hypercube graph $Q_{\A_*}$, it is triangle-free.
    All the conditions of Lemma~\ref{lem:contractible-pieces} are satisfied with $k=8$ and $e=16$.
    Therefore
    \begin{equation*}
        A_1(G(\A_*),b)\cong F_9,\qquad A_n(G(\A_*),b)=0\quad\text{for all }n\geq2.
    \end{equation*}

    The projectivization of $\A_*$ has five triple points: two in the affine plane and three at infinity.
    All other intersection points are double points.
    Thus $t(\A_*)=5$, and Proposition~\ref{prop:rank-three} gives
    \begin{equation*}
        K(\A_*)\simeq\bigvee_{j=1}^{9}S^1.
    \end{equation*}
    On the other hand, by Theorem~\ref{thm:CarranzaKapulkin}, $|N_1G(\A_*)|$ is an Eilenberg--Mac Lane space of type $K(F_9,1)$.
    Consequently,
    \begin{equation*}
        K(\A_*)\simeq |N_1G(\A_*)|\simeq\bigvee_{j=1}^{9}S^1.
    \end{equation*}
\end{example}

\begin{remark}\label{rem:higher-rank-counterexamples}
    Example~\ref{disasph-not-NPC} can be extended to arrangements of arbitrary rank $r\geq3$.
    Let $\A_r$ be the product of $\A_*$ with the Boolean arrangement of rank $r-3$.
    Then $\A_r$ is an essential central arrangement of rank $r$ with $r+4$ hyperplanes, and
    \begin{equation*}
        G(\A_r)\cong G(\A_*)\cart I_1^{\cart(r-3)},\qquad K(\A_r)\cong K(\A_*)\times[0,1]^{r-3}.
    \end{equation*}
    For any vertex $(b,u)$ of $G(\A_*)\cart I_1^{\cart(r-3)}$, setting the coordinates of the second factor to those of $u$ one at a time gives a discrete deformation retraction onto $G(\A_*)\cart\{u\}$ fixing $(b,u)$.
    Thus
    \begin{equation*}
        A_1(G(\A_r),(b,u))\cong F_9,\qquad A_n(G(\A_r),(b,u))=0\quad\text{for all }n\geq2.
    \end{equation*}
    The triangle in the vertex link of $K(\A_*)$ that does not span a simplex remains such a triangle in the link of a product vertex.
    Hence $K(\A_r)$ is not non-positively curved.
\end{remark}

\section*{Acknowledgments}
The authors would like to thank Luigi Caputi, Takuya Saito, and Masahiko Yoshinaga for their interest in this work and their helpful comments on an earlier draft of the manuscript.
In particular, we thank Takuya Saito for suggesting the formula for the rank of the discrete fundamental group in Proposition~\ref{prop:rank-three}.
The second author was supported by JSPS KAKENHI Grant Number JP24K16926 and JSPS Bilateral Program Grant Number JPJSBP120256504.

\section*{AI disclosure}
ChatGPT was used to assist with literature searches, the construction of examples, the verification of proofs, and the generation of TikZ code.
The authors independently verified all details and take full responsibility for the contents of this paper.

\printbibliography

\end{document}